\documentclass[12pt,a4paper]{article}
\usepackage{bbm}

\usepackage{graphicx, color, tikz}
\graphicspath{ {./images/} }
\usepackage{wrapfig}
\usepackage{multicol}
\usepackage[mathscr]{euscript}
\usepackage{subcaption}
\usepackage{hyperref}
\usepackage{epstopdf}
\usepackage{enumerate}
\usepackage{amsmath,amsfonts,amssymb,amsthm,epsfig,epstopdf,titling,url,array}
\usepackage{color}
\usepackage{framed}
\usepackage[utf8]{inputenc}
\usepackage[english]{babel}

\usepackage{xparse}
\usepackage[margin=2.5cm]{geometry}
\usepackage[most]{tcolorbox}
\usepackage[export]{adjustbox}

\NewDocumentCommand{\INTERVALINNARDS}{ m m }{
	#1 {,} #2
}
\NewDocumentCommand{\interval}{ s m >{\SplitArgument{1}{,}}m m o }
{
	\IfBooleanTF{#1}{
		\left#2 \INTERVALINNARDS #3 \right#4
	}{
		\IfValueTF{#5}{
			#5{#2} \INTERVALINNARDS #3 #5{#4}
		}{
			#2 \INTERVALINNARDS #3 #4
		}
	}
}
\newtheorem{theorem}{Theorem}[section]
\newtheorem{corollary}{Corollary}[theorem]
\newtheorem{definition}{Definition}[section]
\newtheorem{lemma}[theorem]{Lemma}

\newtheorem{Observation}{Observation}[section]
\newtheorem{Remark}{Remark}[section]

\newtheorem{Proposition}{Proposition}[section]
\newtheorem{question}[theorem]{Question}

\usepackage{authblk}

\begin{document} 
	\title{\textbf{Infinitely connected periodic Fatou components}}
	\author{Sukanta Das\footnote{Corresponding author, a21ma09005@iitbbs.ac.in}}
	%\author[2]{Subhasis Ghora\footnote{ sg36@iitbbs.ac.in}}
	\author[2]{Tarakanta Nayak\footnote{ tnayak@iitbbs.ac.in}}
	
	%	\footnote{
		%			Supported by University Grants Commission, Govt. of India.}
	\affil[1,2]{Department of Mathematics, School of Basic Sciences, 
		Indian Institute of Technology Bhubaneswar, India}
	%	\affil[2]{Department of Science and Humanities, Indian Institute of Information Technology, Design and Manufacturing, Kancheepuram, India}
	\date{}
	\maketitle
	\begin{abstract}
		In this paper, we investigate transcendental meromorphic functions exhibiting infinitely connected periodic Fatou components. In particular, we consider the family of functions
		$f_\lambda(z)=\frac{1}{e^{z^2}+z+\lambda}$,
		where $\lambda\in\mathbb{R}$, and study the connectivity and dynamical properties of its Fatou components as the parameter varies. We establish the existence of two unique parameters, say $\lambda^{**}\approx  -2.337525$ and $\lambda^*\approx -0.389121$ such that for $\lambda\in (-\infty, \lambda^{**})\cup(\lambda^*,+\infty)$, the Fatou set contains a single unbounded, infinitely connected, completely invariant attracting domain. If $\lambda=\lambda^*$ or $\lambda^{**}$ then the Fatou set of $f_\lambda$ contains of a single unbounded, infinitely connected, completely invariant parabolic domain. Additionally, there exist two parameters, say $\lambda^-<\lambda^{**}$ and $\lambda^+>\lambda^*$ such that for $\lambda\in (-\infty, \lambda^-]\cup[\lambda^+,+\infty)$, the Fatou set of $f_\lambda$ is a single unbounded, infinitely connected Fatou component, and the Julia set is totally disconnected. Further, we show that for every $\lambda\in(-1,\lambda^*)$, the Fatou set contains two infinitely connected periodic Fatou components of period two, one bounded and the other unbounded, which are attracting or parabolic domains. In this parameter range, the Julia set is disconnected but not totally disconnected. Moreover, we present an example of a transcendental meromorphic function, namely $f_{-1.92}$, possessing an infinitely connected Fatou component of period three and, to the best of our knowledge, this is the first kind.
		
		%		
		%		
		%		
		%		In this paper, we investigate the dynamics of the one parameter family $\frac{1}{e^{z^2}+z+\lambda}$ for $\lambda> -1$. The dynamical behavior of these functions, as reflected in the structure of their Fatou and Julia sets, is strongly influenced by the presence of a non-logarithmic singularity of their inverse functions associated associated with certain distinguished omitted value, namely Baker omitted value. In particular, we establish how the existence of a Baker omitted value influences the connectedness of the Julia set and determines the resulting dynamical structure for different ranges of the parameter $\lambda$.
	\end{abstract}
	
	\section{Introduction}
	Let $f:\mathbb{C}\to\widehat{\mathbb{C}}$ be a transcendental meromorphic function with $\infty$ as its only essential singularity. Investigating the dynamics of $f$ entails analyzing the behavior of its sequence of iterates $\{f^n\}_{n \geq 1}$. The \textit{Fatou set} $\mathcal{F}(f)$ of $f$ is known as the maximal open subset of $\mathbb{C}$ where $\{f^n\}_{n \geq 1}$ forms a normal family, while its complement $\mathcal{J}(f) = \mathbb{C} \setminus \mathcal{F}(f)$ is termed as the \textit{Julia set} of $f$. The connected components of $\mathcal{F}(f)$ and $\mathcal{J}(f)$ are referred to as Fatou components and Julia components, respectively. For an overview of this theory, see~\cite{Berg 1993}.
	
	\par Periodic points play a fundamental role in the iteration theory of meromorphic functions, as their orbits provide important information about the local and sometimes the global dynamics. A point $z_0$ is called a \emph{periodic point} of $f$ if $f^p(z_0)=z_0$ for some positive integer $p$, where the smallest such integer is called the \emph{period} of $z_0$; in particular, if $p=1$, then $z_0$ is called a \emph{fixed point} of \(f\). The quantity $t=(f^p)'(z_0)$ is called the \emph{multiplier} of the periodic point. Periodic points are classified as \emph{attracting} if $|t|<1$, with $t=0$ corresponding to a \emph{super-attracting} point; \emph{indifferent} if $|t|=1$, in which case they are further classified as \emph{rationally indifferent} or \emph{parabolic} if $t^m=1$ for some positive integer $m$, and \emph{irrationally indifferent} if $t=e^{2\pi i\alpha}$ for some $\alpha\in\mathbb{R}\setminus\mathbb{Q}$; and \emph{repelling} if $|t|>1$.

	\par Given a Fatou component $V$, let $V_k$ denote the Fatou component containing $f^k(V)$ for every integer $k \geq 0$, with $V_0 = V$. Also, $V$ is termed \emph{periodic} if $V_p = V$ for some integer $p \geq 1$, where the minimal such integer $p$ is its period.
	
	Every $p$-periodic Fatou component $V$ is one of the types: an \emph{attracting domain}, a \emph{parabolic domain}, a \emph{Siegel disk}, a \emph{Herman ring}, or a \emph{Baker domain} (see~\cite{Berg 1993} for a detailed classification). A Fatou component $W$ is called a \emph{wandering domain} if none of its forward images $W_k$ are periodic. A Fatou component $V$ is said to be \emph{invariant} if $f(V) \subseteq V$, \emph{backward invariant} if $f^{-1}(V) \subseteq V$, and \emph{completely invariant} if it satisfies both conditions simultaneously. Since neither Siegel disks nor Herman rings are backward invariant, and wandering domains are not forward invariant, any completely invariant Fatou component must be an attracting domain, a parabolic domain, or a Baker domain.

	\par The \emph{connectivity} of a Fatou component $U$ is defined as the number of connected components of $\widehat{\mathbb{C}} \setminus U$, and $U$ is called \emph{multiply connected} if its connectivity exceeds $1$. In 1976, Baker~\cite{Baker 1976} constructed the first example of an entire function possessing a multiply connected Fatou component, which turned out to be an infinitely connected wandering domain. Later, in 1984, Baker established that every multiply connected Fatou component of an entire function is necessarily wandering (see Theorem~3.1,~\cite{Baker 1984}), a property that fails to extend to transcendental meromorphic functions with poles. 
	%	 Subsequently, in 1990, Baker, Kotus, and Yinian~\cite{BakerKotusLu 1990} produced the first meromorphic function with an infinitely connected Fatou component, which was likewise a wandering domain. 
	
	This naturally prompted the search for meromorphic functions with poles exhibiting infinitely connected periodic Fatou components. Keen and Kotus~\cite{KeenKotus 1997} provided the first such example in 1997 by showing that for $f(z) = \lambda \tan z$ with $|\lambda| < 1$, the whole Fatou set consists of a single infinitely connected domain which is in fact the attracting basin of the fixed point $0$. In 2007 and 2010, Guru Prem Prasad and Nayak~\cite{GuruNayakSahoo 2007, GuruNayakSahoo 2010} constructed further examples of meromorphic functions whose Fatou sets have infinitely connected periodic components. In particular, the Fatou sets are infinitely connected basins of attracting fixed points. In 2015, Nayak~\cite{Nayak 2015} posed the question of whether a meromorphic function with an omitted value can admit two infinitely connected Fatou components. Ghora, Sahoo, and Nayak~\cite{GhoraNayakSahoo 2021} answered this affirmatively in 2023 by showing that $h(z) = \frac{\lambda}{e^z + z}$ for $\lambda > e + 1$ possesses non-invariant periodic Fatou components. Indeed, their example involves unbounded and infinitely connected Fatou components. To the best of our knowledge, $g$ represents the first known example of this phenomenon. This naturally leads to the question of whether other functions can exhibit unbounded, infinitely connected, invariant or non-invariant periodic Fatou components. In particular, the existence of functions possessing infinitely connected periodic Fatou components of period greater than two remains an open problem. Motivated by these considerations, we seek to construct new examples exhibiting such dynamical behaviour, as well as infinitely connected completely invariant Fatou components.

	\par In this paper, we investigate the dynamical properties of the one-parameter family of functions $$f_\lambda(z)=\frac{1}{e^{z^2}+z+\lambda}~\mbox{for}~\lambda \in \mathbb{R}$$ with particular emphasis on infinitely connected periodic Fatou components. 
	\par We use the following notations to present our results throughout the paper, and we discuss the purpose of each choice in the relevant sections.
	\begin{equation}\label{Defining functions}
		L(x)=\dfrac1x-x-e^{x^2}~\mbox{for}~x\neq 0,
	\end{equation} 
	\begin{equation}\label{Formula of G}
		G(x)=x^2+2x^3e^{x^2}~\mbox{and}
	\end{equation}
	\begin{equation}\label{Formula of M}
		M(t)=\frac{2t^3e^{t^2}}{1+t^2}~\mbox{for}~t>0. 
	\end{equation}
	Denote the unique positive solutions of $G(x)=1$ and $M(t)=1$ by $x^*$ and $x^{**}$ respectively. Also, denote
	\begin{equation}\label{Lambda values}
		L(x^*)=\lambda^*~\mbox{and}~L(x^{**})=\lambda^{**}.
	\end{equation} Further, let $H(z)=e^{z^2}+z$ and $
	K=\left\{z\in\mathbb C:|z|=\frac{2}{3},\
	|\Im(H(z))|\leq \frac{3}{2}\right\}
	$. Denote \begin{equation}\label{lambda plus}
		\lambda^+=\max_{z\in K}\left\{-\Re (H(z))+\sqrt{\frac{9}{4}-(\Im (H(z)))^2}\right\}
	\end{equation} and 
	\begin{equation}\label{lambda minus}\lambda^-=-\frac{13}{6}-e^{\frac{4}{9}}.
	\end{equation}
	Later we prove in detail in Lemma~\ref{Attracting fx points}(1) that for each $\lambda \in \mathbb{R}$, the function $f_\lambda$ has a unique positive fixed point, denoted by $x_\lambda$. Furthermore, $x_1$ denotes the attracting fixed point of $f_\lambda$ when $\lambda < \lambda^{**}$, as established in Lemma~\ref{Attr fx point for neg lambda}(1). We need $x_\lambda$ and $x_1$ to state the first result of this paper.
	\begin{theorem}(Infinitely connected invariant Fatou component)\label{Totally dis Julia set}
		The Fatou set of $f_\lambda$ has an infinitely connected, completely invariant Fatou component $U$ as follows:
		\begin{enumerate}
			\item If $\lambda\in(-\infty, \lambda^{**})$, then $U$ is an attracting domain corresponding to the attracting fixed point $x_1$. In particular, if $\lambda\leq \lambda^-$, then $U$ is the only Fatou component.
			\item If $\lambda\in(\lambda^*,\infty)$, $U$ is an attracting domain corresponding to the attracting fixed point $x_\lambda$. In particular, if $\lambda\geq \lambda^+$, then $U$ is the only Fatou component.
			\item If $\lambda=\lambda^*$ or $\lambda^{**}$, then $U$ is a parabolic domain corresponding to the parabolic fixed point $x^*$ or $x^{**}$ respectively.
		\end{enumerate}
	\end{theorem}
	\par The following remark is worth mentioning.
	\begin{Remark}\label{No HR}
		\begin{enumerate}
			\item For each $\lambda\in (-\infty, \lambda^{**}]\cup[\lambda^*, \infty)$, $f_\lambda$ has a completely invariant Fatou component, hence $f_\lambda$ does not have any Herman ring.
			
			\item Since for $\lambda\in (-\infty, \lambda^-]\cup[\lambda^+,+\infty)$, the Julia set $\mathcal{J}(f_\lambda)$ is totally disconnected, every component of the boundary of $f_\lambda^{-1}(U)$ is a singleton.
		\end{enumerate}
	\end{Remark}
	The next theorem proves the existence of two infinitely connected $2$-periodic Fatou components of $f_\lambda$ whenever $\lambda\in(-1,\lambda^*)$, which gives an affirmative answer to the question posed above, yielding the second known example of this kind.

	\begin{theorem}(Infinitely connected $2$-periodic Fatou component)\label{zero_attracting_2cycle}
		Let $\lambda^*$ be defined in (\ref{Lambda values}) and $\lambda\in (-1,\lambda^*)$. Then $f_\lambda$ has a unique $2$-cycle $\{a_\lambda,b_\lambda\}$ in $(0,\infty)$ satisfying
		$0<a_\lambda<x_\lambda<b_\lambda$, where $x_\lambda$ is the unique positive fixed point of $f_\lambda$.
		Also, this cycle is either attracting or parabolic, and the orbit of $0$ converges to this $2$-cycle. Moreover, in this case, the Julia
		set is disconnected but not totally disconnected and $f_\lambda$ has no Herman ring.
	\end{theorem}
	\par The next result deals with the existence of an infinitely connected $3$-periodic attracting domain of $f_\lambda$ for $\lambda=-1.92$. To the best of our knowledge, this provides the first example of this kind. 
	\begin{theorem}(Infinitely connected $3$-periodic Fatou component)\label{Thm 3 periodic}
		The function $f_{-1.92}(z)=\frac{1}{e^{z^2}+z-1.92}$ has an infinitely connected $3$-periodic attracting domain.
	\end{theorem}

	The paper is organized as follows. In Section~\ref{Influence of bov}, we review known results regarding a distinguished singular value of $f_\lambda$, known as the \emph{Baker omitted value}, and examine its dynamical influence when it lies in the Fatou set; these properties serve as essential ingredients for proofs later. Sections~\ref{Propositions} and~\ref{Useful lemmas} establish several preliminary propositions and technical lemmas concerning the properties and real dynamics of $f_\lambda$, which are used in the proofs of the Theorem~\ref{Totally dis Julia set}, \ref{zero_attracting_2cycle}, and~\ref{Thm 3 periodic}. The proofs of these theorems are presented in Section~\ref{Dynamics:Fatou set}. We conclude by highlighting some open problems suggested by our findings.

	\section{Some useful lemmas}\label{Influence of bov}
	In this section, we focus on a special type of singular value of the function, known as a \emph{Baker omitted value}, which plays a key role in our proofs. To make it more precise, we require the following definition.
	\begin{definition}(Singular value) A point $s\in\widehat{\mathbb{C}}$ is called a \emph{singular value} (or \emph{singularity} of $f^{-1}$) of $f$ if at least one branch of $f^{-1}$ cannot be defined in any neighborhood of $s$. Equivalently, for every neighborhood $U$ of $s$, there exists a component $U_{-1}$ of $f^{-1}(U)$ such that $f:U_{-1}\to U$ is not injective.
	\end{definition}
	\par The set of singular values of $f$ consists of all critical values, asymptotic values, and their limit points (see~\cite{Berg 1993}). Here, a critical value is the image $f(z_0)$ of a point $z_0$ at which either $f'(z_0) = 0$ or $f$ has a multiple pole, whereas an asymptotic value $a$ is the limit to which $f(\gamma(t))$ converges along some continuous path $\gamma(t) \to \infty$ as $t \to \infty$.
	
	\par An omitted value of a meromorphic function $f$ is a point $a \in \widehat{\mathbb{C}}$ that does not belong to $f(\mathbb{C})$. Since every omitted value is necessarily an asymptotic value (see~\cite{Iversen 1914}), it is also a singular value of $f$. 
	
	\par Now we present the definition of Baker omitted value, introduced by Chakra et al.~\cite{ChakraChakrabortyNayak 2016}. For this purpose, we define $D_r(a)$ as the open disk centered at $a$ with radius $r$, measured with respect to the spherical distance on $\mathbb{\widehat{C}}$.
	
	\begin{definition}(Baker omitted value)
		An omitted value $a\in\widehat{\mathbb{C}}$ of a transcendental meromorphic function $f$ is said to be Baker omitted value (in short, bov) if there exists some $r>0$ such that the disk $D_r(a)$, $f^{-1}(D_r(a))$ is infinitely connected, and each component of the boundary of $f^{-1}(D_r(a))$ is bounded.
	\end{definition}
	In the same work, Chakra et al.\ showed that whenever a bov exists, it is unique. Furthermore, for entire functions, a bov can only be at $\infty$, whereas for transcendental meromorphic functions with poles, any bov must be a finite complex number. Several explicit families admitting bov can be found in~\cite{ChakraChakrabortyNayak 2016, DasNayak 2024, DasGhoraNayak 2026, GhoraNayakSahoo 2021}. A key distinguishing feature of a bov is that the preimage of any neighborhood containing it consists of a single connected component, a property that generally fails for arbitrary omitted values of $f$ (see Lemma~2.3, \cite{ChakraChakrabortyNayak 2016}). 
	
	\par Recently, in 2026, Das et al. established the existence of bov for a broad class of entire maps called exponential polynomials. The following lemma is Theorem 1.1 of \cite{DasGhoraNayak 2026}.
	\begin{lemma}\label{BOV Example}
		If  $Q_1$  and $P_2$ are non-constant polynomials, and $P_1$ is a non-zero polynomial, which is possibly constant, then the exponential polynomial $P_1e^{Q_1}+P_2$ has bov (at $\infty$).
	\end{lemma}
	Observe that if an entire function $f$ admits a bov, then every $a \in \mathbb{C}$ is the bov of the meromorphic function $\frac{1}{f}+a$. This observation leads directly to the following remark, which plays a central role in the proofs of our main theorems in Section~\ref{Dynamics:Fatou set}.
	\begin{Remark}\label{BOV}
		Taking, $P_1(z)=1,Q_1(z)=z^2$ and $P_2(z)=z+\lambda$, $\lambda\in\mathbb{C}$ in Lemma \ref{BOV Example} we have $e^{z^2}+z+\lambda$ has bov at $\infty$. Consequently, $f_\lambda(z)=\frac{1}{e^{z^2}+z+\lambda}$ has bov at $0$. 
	\end{Remark}
	
	\par We now describe how the presence of a bov in the Fatou set affects the global dynamics of $f$. The next three lemmas, established by Ghora et al.~\cite{GhoraNayakSahoo 2021}, encapsulate the resulting dynamical consequences. It is well known that a Fatou component $V$ is said to land eventually on a Fatou component $U$ if $f^k(V) = U$ for some $k \geq 1$.
	\begin{lemma}\label{Infinitely connected}
		Let $f$ be a meromorphic function having bov, and the bov is in a Fatou component $U$ of $f$. Then a Fatou component of $f$ is infinitely connected if and only if it eventually lands on $U$. Furthermore, every other Fatou component is either simply connected or eventually lands on a Herman ring.
	\end{lemma}
	\begin{lemma}\label{Totally disconnected Julia set}
		Let $f$ be a meromorphic function having bov, and the bov is in a Fatou component of $f$. If an invariant Fatou component of $f$ contains the bov, then it is completely invariant. Further, if the invariant Fatou component is an attracting domain and all the critical values are compactly contained in it, then the Julia set is totally disconnected.
	\end{lemma}
	
	\begin{lemma}\label{2-periodic Fatou component}
		Let $f$ be a meromorphic function having a bov, and suppose that $f$ has a $2$-periodic Fatou component which is either
		\begin{enumerate}
			\item a Baker domain, or
			\item an attracting domain or a parabolic domain containing the bov.
		\end{enumerate}
		Then $f$ has no Herman rings.
	\end{lemma}
		
	\section{Basic properties of $f_\lambda$}\label{Propositions}
	Here, we establish several basic properties of $f_\lambda$, $\lambda\in\mathbb{R}$, that will be used in proving our main results. For $\lambda \in \mathbb{R}$, we have $f_\lambda(\bar{z}) = \overline{f_\lambda(z)}$ for all $z\in\mathbb{C}$, from which the following proposition follows immediately.
	
	\begin{Proposition}\label{z, bar(z) in the Fatou set}
		\begin{enumerate}
			\item $z\in \mathcal{F}(f_\lambda)$ if and only if $\overline z\in \mathcal{F}(f_\lambda)$.
			\item Periodic points, critical points and critical values of $f_\lambda$ occur in conjugate pairs.
		\end{enumerate}
	\end{Proposition}
	\begin{proof}
		First we prove that $f_\lambda^n(\bar{z})=\overline {f_\lambda^n(z)}$ for all $n\geq 1$ by induction. For $n=1$, it is easy to observe that $f_\lambda(\bar{z})=\overline {f_\lambda(z)}$ as $\lambda\in\mathbb{R}$. Suppose that $f_\lambda^k(\bar z)=\overline{f_\lambda^k(z)}$ for some $k\geq 1$. Then $f_\lambda^{k+1}(\bar z)=f_\lambda(f_\lambda^k(\bar z))=f_\lambda(\overline{f_\lambda^k(z)})=\overline{f_\lambda(f_\lambda^k(z))}=\overline{f_\lambda^{k+1}(z)}$, where we have used the identity $f_\lambda(\bar w)=\overline{f_\lambda(w)}$ with $w=f_\lambda^n(z)$. Hence, by induction, $f_\lambda^n(\bar z)=\overline{f_\lambda^n(z)}$ for every $n\geq 1$. 
		
		\begin{enumerate}
			\item 
			\par If $z\in\mathcal{F}(f_\lambda)$ then $\{f_\lambda^n\}_{n\geq 1}$ is normal at $z$. This gives that $\{\overline{f_\lambda^n}\}_{n\geq 1}$ is normal at $z$. Therefore, by the observation made in the previous paragraph, $\{f_\lambda^n\}_{n\geq 1}$ is normal at $\bar z$. Consequently, $\overline z\in \mathcal{F}(f_\lambda)$. 
			\item Note that for $\lambda\in\mathbb{R}$, $f_\lambda^n(\bar{z})=\overline {f_\lambda^n(z)}$ for all $n\geq 1$. This implies that periodic points occur in conjugate pairs. 
			
			\par It is also straightforward to observe that $f'_\lambda(\bar{z})=\overline {f'_\lambda(z)}$. 
			If $c$ is a critical point, then $f_\lambda'(c)=0$, and hence
			$f_\lambda'(\overline{c})=\overline{f_\lambda'(c)}=0$. Thus, $\overline{c}$ is also a critical point. Consequently, the critical points occur in conjugate pairs.
			\par For any critical point $c$ of $f_\lambda$, if $v=f_\lambda(c)$ then $f_\lambda(\bar c)=\overline{f_\lambda(c)}=\bar v$. Thus, $\bar v$ is the image of the critical point $\bar c$, and hence is also a critical value of $f_\lambda$.
		\end{enumerate}	
	\end{proof}
    
	Although we shall treat real poles of $f_\lambda$ in more detail in the next section, in order to deal with critical points of $f_\lambda$ we need to look at multiple poles of $f_\lambda$.  
	\par Throughout the paper we denote $H_\lambda(x)=e^{x^2}+x+\lambda$. It is important to mention here that the function 
	\begin{equation}\label{Formula H lambda}
		H'_\lambda(x)=2xe^{x^2}+1
	\end{equation} has a role to play in determining multiple poles of $f_\lambda$. Since $H''_\lambda(x)=2e^{x^2}(1+x^2)>0$, $H'_\lambda$ is strictly increasing on $\mathbb{R}$. Further, $\lim_{x\to+\infty}H'_\lambda(x)=+\infty$ and $\lim_{x\to-\infty}H'_\lambda(x)=-\infty$, $H'_\lambda$ has a unique root $c_0$ say. Since $H'_\lambda(0)=1$, $c_0<0$. Moreover, $H_\lambda'(x)<0$ on $(-\infty, c_0)$ and $H_\lambda'(x)<0$ on $(c_0,+\infty)$. Numerically $c_0\approx-0.419365$.
	
	\begin{Proposition}\label{Multiple pole}
		Let $c_0$ denote the unique real solution of  $2xe^{x^2}+1=0$ and $\lambda_0=\frac{1}{2c_0}-c_0$. Then $\lambda_0$ is the only real number such that $f_{\lambda_0}$ has a multiple pole. Further, the multiple pole of $f_\lambda$ is unique and is of order $2$. Indeed, the multiple pole is $c_0$. 
	\end{Proposition}
	
	\begin{proof}
		Let $f_\lambda$ have a multiple pole, say $c$, for some real $\lambda$. Then 	\begin{equation}\label{eq:multiple-pole-conditions}
			e^{c^2}+c+\lambda=0,
			\qquad
			2ce^{c^2}+1=0.
		\end{equation}
		It follows from the second equation of (\ref{eq:multiple-pole-conditions}) that $c\neq 0$. Substituting $e^{c^2}=-\frac{1}{2c}$ into the first equation in (\ref{eq:multiple-pole-conditions}), we obtain
		$\lambda=\frac{1}{2c}-c$. Comparing the imaginary parts on both sides of $\lambda=\frac{1}{2c}-c$ we have $-\frac{1}{2{|c|}^2}\Im(c)=\Im(c)$. If $\Im(c)\neq 0$ then $2{|c|}^2=-1$ which is not possible. Therefore, $c$ is real. Since $c_0$ is the unique real solution of  $2xe^{x^2}+1=0$, we must have $c=c_0$ and therefore, $\lambda=\lambda_0=\frac{1}{2c_0}-c_0$.
		
		\par The double derivative of the function $H_\lambda(z)=e^{z^2}+z+\lambda$ is $2e^{z^2}(2z^2+1)$, which is non-zero at $z=c_0$. Thus, $f_\lambda$ has a pole of order exactly two at $c_0$.
	\end{proof}

	Though real parameters are our main focus, the following is worth for a remark
	\begin{Remark}
		There are infinitely many solutions of $2ce^{c^2}+1=0$. For each such solution $c$, we consider $\lambda_c=\frac{1}{2c}-c$. Thus, $f_{\lambda_c}$ has a multiple pole at $c$ and that is in fact a double pole. 
	\end{Remark}
	
	\par Next, we  identify all critical points of $f_\lambda$ for real values of $\lambda$, beginning with the following definition.
	\begin{definition}(Lambert $W$-function)
		The \emph{Lambert $W$-function} is the multivalued inverse of the map $f(w)=we^w$, written by $W(z)e^{W(z)}=z$, $z\in\mathbb{C}$. 
	\end{definition} 
	
	\par Since $f$ is an entire function and not injective, $W$ has infinitely many branches namely $W_k$, $k\in\mathbb{Z}$, and each satisfies $W_k(z)e^{W_k(z)} = z$. The branch corresponding to $k = 0$ is referred to as the \emph{principal branch} of the Lambert $W$-function. Each $W_k$ defines a single-valued analytic inverse of $f$ on an appropriately slit complex plane: specifically, $W_0$ is analytic on $\mathbb{C} \setminus (-\infty, -\frac{1}{e}]$ with $(-\infty, -\frac{1}{e}]$ as branch cut, whereas for $k \neq 0$, $W_k$ is analytic on $\mathbb{C} \setminus (-\infty, 0]$ with $(-\infty, 0]$ as branch cut. In particular, each branch $W_k$ is well-defined for all $a > 0$. 
 
	It is also worth noting that except for the points on the branch cuts, each branch satisfies the conjugate symmetry relation $W_k(\overline{z}) = \overline{W_{-k}(z)}$. For a comprehensive treatment of the Lambert $W$-function, we refer the reader to~\cite{Corless 1996}.
	
	%%%%%%%%%%%%%%%%%%%%
	Recall that $f_{\lambda_0}$ has a double pole at $c_0$.
	\begin{Proposition}{(Critical points)}\label{Cr point cr value}
		For $\lambda\in\mathbb{R}\setminus\{\lambda_0\}$, all the critical points of  $f_\lambda$ are given by $c_k=-\frac{1}{2e^{\left(\frac{1}{2}W_k\left(\frac{1}{2}\right)\right)}}$, $k\in\mathbb{Z}$.
	\end{Proposition}
	
	\begin{proof}
		\par Since $f'_\lambda(z)=-\frac{2ze^{z^2}+1}{{(e^{z^2}+z+\lambda)}^2}$ and $\lambda\in\mathbb{R}\setminus\{\lambda_0\}$, every critical point $c$ of $f_\lambda$ satisfies $2ce^{c^2}=-1$. Squaring this equation and setting $u=2c^2$, we obtain $ue^u=\frac{1}{2}$, and hence $u=W_k\left(\frac{1}{2}\right)$ for some integer $k$ by the definition of the Lambert $W$-function. Therefore, $c^2=\frac{1}{2}W_k\left(\frac{1}{2}\right)$. Putting this value of $c^2$ in $2ce^{c^2}=-1$ we get $c=-\frac{1}{2e^{\left(\frac{1}{2}W_k\left(\frac{1}{2}\right)\right)}}$ for some integer $k$. 
		
		\par On the other hand, it is easy to see that each complex number $-\frac{1}{2e^{\left(\frac{1}{2}W_k\left(\frac{1}{2}\right)\right)}}$ is a critical point of $f_\lambda$. Corresponding to each $k$, we denote the critical point by $c_k$, given by \begin{equation}\label{critical points} c_k=-\frac{1}{2e^{\left(\frac{1}{2}W_k\left(\frac{1}{2}\right)\right)}}, k\in\mathbb{Z}.
		\end{equation} Thus, the conclusion follows.
	\end{proof}
	
	\par Throughout this paper, we denote $\lambda_0=\frac{1}{2c_0}-c_0$. The function $f_{\lambda_0}$ has a multiple pole. Since $c_0\approx-0.419365$, we have $\lambda_0=\frac{1}{2c_0}-c_0\approx-0.772914479$.
	
	Although by Proposition \ref{z, bar(z) in the Fatou set}(2), critical points of $f_\lambda$ occur in conjugate pairs, the following observations are worth mentioning.
	\begin{Observation}
		For each $k$, $c_k=\overline{c_{-k}}$. This is because $
		\overline{c_{-k}}=\overline{\left[-\frac{1}{2e^{\frac{1}{2}W_{-k}\left(\frac{1}{2}\right)}}\right]}=-\frac{1}{2e^{\frac{1}{2}\overline{W_{-k}\left(\frac{1}{2}\right)}}}=-\frac{1}{2e^{\frac{1}{2}W_k\left(\frac{1}{2}\right)}}=c_k$ as $W_k(\overline{z})=\overline{W_{-k}(z)}$.
	\end{Observation}
	The following observation on Lambert's $W$-function is crucial in the proof of Proposition \ref{critical_values_bound}.
	\begin{Observation}\label{Imaginary part estimate}
		Let $W_k$ denote the $k$-th branch of the Lambert $W$-function and let $c_k$ be as defined in Equation (\ref{critical points}).
		Then for every $k\in\mathbb Z$ with $|k|\geq 2$,
		$\left|\Im{(2c_k^2)}\right|
		>(2|k|-1)\pi\geq 3\pi$.
	\end{Observation}
	
	\begin{proof}
		Since for each $k$, $c_k$ is a critical point of $f_\lambda$, it is easy to see that $2c_k^2=W_k\left(\frac{1}{2}\right)$. Standard branch-location property of the Lambert $W$-function (see Page 344, \cite{Corless 1996}) gives that for $x>0$ and $k\geq 1$, $$(2k-1)\pi<\Im{(W_k(x))}<2k\pi.$$
		In particular, taking $x=\frac{1}{2}$, we have
		$(2k-1)\pi<\Im{\left(W_k\left(\frac{1}{2}\right)\right)}<2k\pi$, for $k\geq 1$. Thus, for $k\geq 2$, we have
		$$\Im{(2c_k^2)}=\Im{\left(W_k\left(\frac{1}{2}\right)\right)}>(2k-1)\pi\geq 3\pi.
		$$ For negative indices, we use
		$W_{-k} {\left(\frac{1}{2}\right)}={W_k\left(\frac{1}{2}\right)}$ to conclude. Combining the estimates for positive and negative indices, for  $|k|\geq 2$ we have $$\left|\Im{(2c_k^2)}\right|
		>(2|k|-1)\pi\geq 3\pi.$$ 
	\end{proof}
	
	\par The next proposition describes the location of the critical values of $f_\lambda$ for certain parameter values of $\lambda$. Recall from Proposition \ref{Multiple pole} that $\lambda_0=\frac{1}{2c_0}-c_0$, which is approximately $-0.772143$.
	\begin{Proposition}\label{critical_values_bound}
		For each $\lambda\in(-\infty, -\frac{3}{2}+\lambda_0)\cup (\frac{3}{2}+\lambda_0,+\infty)$, if $c$ is a critical point of  $f_\lambda$ then
		$|f_\lambda(c)|<\frac{2}{3}$.
	\end{Proposition}
	
	\begin{proof}
		If $c$ is any critical point of $f_\lambda$, then
		$e^{c^2}=-\frac{1}{2c}$, and the corresponding critical value is $f_\lambda(c)=\frac{1}{\lambda+c-\frac{1}{2c}}$. Note that $c$ can't be purely imaginary.
		
		\par First, consider the unique real critical point $c_0$. Then, by the assumption, it is easy to see that if $\lambda\in (\frac{3}{2}+\lambda_0,+\infty)$ then
		$\left|\lambda+c_0-\frac{1}{2c_0}\right|=|\lambda-\lambda_0|>\frac{3}{2}$, and if $\lambda\in (-\infty, -\frac{3}{2}+\lambda_0)$ then
		$\left|\lambda+c_0-\frac{1}{2c_0}\right|=|\lambda-\lambda_0|>\frac{3}{2}$. In both situations, we have
		$|f_\lambda(c_0)|<\frac{2}{3}$.
		
		\par  Now we deal with non-real critical points of $f_\lambda$. In view of Proposition \ref{z, bar(z) in the Fatou set}(2), it is enough to consider either $c_k$ or $c_{-k}$ for all $k\neq 0$. 
		
		Let $c=a+ib$ be an arbitrary non-real critical point of $f_\lambda$. Then $a,b\neq 0$. Let \begin{equation}\label{Real imaginary part W}
			w=2c^2 ~\mbox{and}~t=|w|=2|c|^2.
		\end{equation} Since $e^{c^2}=-\frac{1}{2c}$, we have
		$we^w=\frac12$.
		Further, $\frac1{2c}=\frac{\overline c}{2|c|^2}$
		gives that
		$\Im\left(c-\frac1{2c}\right)=b\left(1+\frac1t\right)$.
		Also, note that $a^2-b^2=\frac{\Re(2c^2)}{2}$ and
		$a^2+b^2=\dfrac t2$, so
		$b^2=\dfrac{t-\Re(2c^2)}{4}$. Thus, we write
		\begin{equation}\label{eq:imaginary}
			\left|\Im\left(c-\frac1{2c}\right)\right|
			=\frac12\sqrt{t-\Re(2c^2)}\left(1+\frac1t\right).
		\end{equation}
		Since $c$ is not purely imaginary, with out loss of generality we may assume that $\Im(2c^2)>0$. Since $we^w=\dfrac12$, we obtain
		$$
		w=\frac12e^{-w}
		=\frac12e^{-\Re(2c^2)}(\cos \Im(2c^2)-i\sin \Im(2c^2)).
		$$
		Comparing moduli and real and imaginary parts of $w$ we have
		\begin{equation}\label{eq:parts}
			t=\frac12e^{-\Re(2c^2)},\qquad
			\Re(2c^2)=t\cos \Im(2c^2),\qquad
			\Im(2c^2)=-t\sin \Im(2c^2).
		\end{equation}
		Since $\Im(2c^2)>0$, the last equation in (\ref{eq:parts}) implies $\sin \Im(2c^2)<0$. Therefore, $\Im(2c^2)>\pi$ and consequently
		$$
		\frac1t=\frac{-\sin \Im(2c^2)}{\Im(2c^2)}<\frac1{\Im(2c^2)}<\frac1\pi.
		$$
		In other words, $t>\pi$. The first equation in \eqref{eq:parts} gives
		$\Re(2c^2)<0$, and therefore by the second equation of (\ref{eq:parts}), $\cos \Im(2c^2)<0$. So we have,
		$$
		\Im(2c^2)\in\left(2\pi j+\pi,2\pi j+\frac{3\pi}{2}\right)
		$$
		for some integer $j\geq0$.	
		\par If $j\geq1$, then $t>\Im(2c^2)>3\pi>9$. Since $\Re(2c^2)<0$, Equation
		\eqref{eq:imaginary} yields
		$$\left|\Im\left(c-\frac1{2c}\right)\right|
		=\frac12\sqrt{t-\Re(2c^2)}\left(1+\frac1t\right)
		>\frac12\sqrt t>\frac32.$$ The remaining case is when $j=0$. In this case, $\pi<\Im(2c^2)<\dfrac{3\pi}{2}$. We claim that there is exactly one critical point $c$ of $f_\lambda$ for which $\Im(2c^2)\in (\pi, \frac{3\pi}{2})$ and indeed $c=c_1$. Recall from Equation (\ref{critical points}) that all critical points of $f_\lambda$ are given by $c_k=-\frac{1}{2e^{\left(\frac{1}{2}W_k\left(\frac{1}{2}\right)\right)}}$, where $k\in\mathbb{Z}$. By Observation \ref{Imaginary part estimate}, for any $k$ with $|k|\geq 2$, we have $$|\Im(2c_k^2)|\geq 2\pi|k|-\pi>3\pi.$$ In other words, for any $k$ with $|k|\geq 2$, $\Im(2c_k^2)$ does not belong to $(\pi, \frac{3\pi}{2})$. Moreover, $\Im(2c_0^2)=0$ and $c_{\pm 1}\approx 0.79504044\pm1.32727870i$. This clearly gives that $$\Im(2c_{-1}^2)\approx -4.22096096\notin(\pi, \frac{3\pi}{2})~\mbox{and}~ \Im(2c_{1}^2)\approx 4.22096096\in (\pi, \frac{3\pi}{2}).$$ So the claim is proved.
		
		\par A simple calculation gives that, $\left|\Im\left(c_1-\frac{1}{2c_1}\right)\right|\approx1.60451614>\frac{3}{2}$. Since $\lambda$ is real, by the above discussions, for each $k\geq 1$ we have
		$$\left|\lambda+c_k-\frac{1}{2c_k}\right|
		\geq\left|\Im{\left(\lambda+c_k-\frac{k}{2c_k}\right)}\right|=\left|\Im{\left(c_k-\frac{k}{2c_k}\right)}\right|
		>\frac{3}{2}.$$ Consequently, $|f_\lambda(c_k)|
		=\frac{1}{\left|\lambda+c_k-\frac{1}{2c_k}\right|}
		<\frac{2}{3}$ for each $k\geq 1$. 		
	\end{proof}		
	
	\par The next proposition plays a key role in proving that $f_\lambda$ admits no $2$-periodic points for certain values of $\lambda$, as established in Lemmas~\ref{lem:no-2-cycle} and~\ref{lem:zero_in_parabolic basin}. To state it, we first require the following definition.
	
	\begin{definition}
		The Schwarzian derivative of an analytic function $f$ is given by $Sf(z)=\frac{f'''(z)}{f'(z)}-\frac{3}{2}\left(\frac{f''(z)}{f'(z)}\right)^2$, where $z$ is such that $f'(z)\neq 0$. 
	\end{definition}
	
	It is well known that the Schwarzian derivative satisfies the composition rule:
	\begin{equation}
		\begin{split}
			S(f \circ  g) &= (Sf\circ g)(g')^2+Sg, \\
			&\text{whenever } \circ \text{ denotes function composition and all the terms make sense.}
		\end{split}
		\label{SD-composition}
	\end{equation}
	For more details, one can refer to (Page 51, \cite{Lehto 1987}).
	
	\begin{Proposition}\label{negative_schwarzian}{(Schwarzian derivative of $f_\lambda$)}
		If $f_\lambda(x)=\frac{1}{e^{x^2}+x+\lambda}$ then, for each $x > 0$, we have   $Sf_\lambda(x)<0$. Further, if $f_\lambda(x)>0$ for $x>0$ then   $Sf_\lambda ^2(x)<0$.
	\end{Proposition}
	
	\begin{proof}
		First we show that  $Sf_\lambda(x)<0$ for each 
		$x>0$.
		\par
		Note that   $f_\lambda '(x)<0$ in $(0,\infty)$ so that its Schwarzian derivative is well-defined. Write $f_\lambda=\psi\circ H_\lambda$, where $$H_\lambda(x)=e^{x^2}+x+\lambda~\mbox{and}~\psi(x)=\frac{1}{x}.$$ Since  $\psi'(x)=-\frac{1}{x^2}$, $\psi''(x)=\frac{2}{x^3}$, and $\psi'''(x)=-\frac{6}{x^4}$, we have $$S\psi(x)=\frac{\psi'''(x)}{\psi'(x)}-\frac{3}{2}\left(\frac{\psi''(x)}{\psi'(x)}\right)^2=\frac{6}{x^2}-\frac{3}{2}\left(-\frac{2}{x}\right)^2=0~\mbox{for all }~x\neq 0.$$ 	
		Therefore, by the composition formula given by Equation (\ref{SD-composition}) gives that \begin{equation*}\label{SC derivative flambda}
			Sf_\lambda(x)=SH_\lambda(x)=\frac{H_\lambda'''(x)}{H_\lambda'(x)}-\frac{3}{2}\left(\frac{H_\lambda''(x)}{H_\lambda'(x)}\right)^2.
		\end{equation*}
		Now, $H_\lambda'(x)=2xe^{x^2}+1$, $H_\lambda''(x)=(4x^2+2)e^{x^2}$, and $H_\lambda'''(x)=(8x^3+12x)e^{x^2}$. Therefore, a simple calculation yields
		\begin{align*}
			Sf_\lambda(x)&=\frac{(8x^3+12x)e^{x^2}}{2xe^{x^2}+1}-\frac{3}{2}\left(\frac{(4x^2+2)e^{x^2}}{2xe^{x^2}+1}\right)^2\\
			&=\frac{2(8x^3+12x)e^{x^2}(2xe^{x^2}+1)-3(4x^2+2)^2e^{2x^2}}{2(2xe^{x^2}+1)^2}.
		\end{align*}
		Let \begin{equation}\label{SD f lambda}
			Sf_\lambda(x)=\frac{N(x)}{2(2xe^{x^2}+1)^2},~\mbox{where}~
			N(x)=e^{x^2}\left[-16\left(x^4+\frac{3}{4}\right)e^{x^2}+16x^3+24x\right].
		\end{equation}
		
		\par Since $e^{x^2}\geq1+x^2$ for $x > 0$,
		$16\left(x^4+\frac34\right)e^{x^2}\geq 16x^6+16x^4+12x^2+12$. This can be written as, $N(x)\leq-4e^{x^2}(2x^3 +x-1)^2 +2 (x-1)^2$, which is clearly negative for each $x>0$.
		%	\par  If $0 < x\leq\frac12$, then  $-4 x^3\geq \frac{-1}{2}$  and $3(x-1)^2\geq \frac{3}{4}$ give  that $P(x) >1$. If $x\geq\frac12$, then putting $t=2x-1$, we have
		%		\begin{equation}\label{P(x) expression}
			%			P(x)=\frac{t^6}{4}+\frac{3t^5}{2} +\frac{19t^4}{4}+7t^3+\frac{27t^2}{4}-\frac{13t}{2} +\frac94.
			%		\end{equation}
		%		Now, the last three terms can be written as
		%		$$ \frac{27t^2}{4}-\frac{13t}{2}+\frac94 = \frac{27}{4}\left(t-\frac{13}{27}\right)^2 +\frac{37}{54}.$$
		%		Hence, it follows that from Equation (\ref{P(x) expression}) that $P(x)\geq 0$ for $x\geq\frac12$. Hence $P(x)>0$ for all $x\geq0$.
		Therefore, from Equation (\ref{SD f lambda}) we have $Sf_\lambda(x)<0$ for each $x > 0$.
		\par Applying the composition formula (see in Equation (\ref{SD-composition})), we have  $$Sf_\lambda ^2 (x) =Sf_\lambda (f_\lambda(x)) (f_\lambda '(x))^2 + Sf_\lambda(x).$$ For $x>0$, if $f_\lambda (x)>0$ then  $Sf_\lambda(f_\lambda(x))<0$ whereas $ Sf_\lambda (x)<0$. Therefore, $Sf_\lambda ^2 (x)<0$ for all $x>0$ for which $f_\lambda(x)>0.$
	\end{proof}
	\begin{corollary}\label{Double Schwarzian negative}
		If $\lambda>-1$ then $f_\lambda(x)>0$ for each $x>0$. Thus, for $\lambda>-1$, by Proposition \ref{negative_schwarzian}, it follows that $Sf_\lambda ^2 (x)<0$. 
	\end{corollary}
	\section{Dynamics on the real line}\label{Useful lemmas}
	
	In this section, we derive a series of auxiliary lemmas that play a crucial role in proving Theorems~\ref{Totally dis Julia set} and~\ref{zero_attracting_2cycle}. Recall that $\lambda_0=\frac{1}{2c_0}-c_0$ and $f_{\lambda_0}$ has a multiple pole at $c_0$. The following lemma determines the real poles of $f_\lambda$. 
	\begin{lemma}{(Real poles of $f_\lambda$)}\label{Real poles}
		Let $c_0$ and $\lambda_0$ be as defined above. Then the following statements hold:
		\begin{enumerate}

			\item If $\lambda<\lambda_0$, then $f_\lambda$ has exactly two distinct real poles, say $p_\lambda$ and $q_\lambda$, satisfying
			$p_\lambda<c_0<q_\lambda$. Moreover, if $\lambda<-1$, then $q_\lambda>0$; if $\lambda=-1$ then $q_\lambda=0$; and if $\lambda\in(-1,\lambda_0)$, then $q_\lambda<0$.
			\item  If $\lambda=\lambda_0$, then $f_\lambda$ has exactly one real pole, namely $c_0$, and this pole is of order two.
			\item  If $\lambda>\lambda_0$, then $f_\lambda$ does not have any real pole.
		\end{enumerate}
	\end{lemma}
	
\begin{figure}[ht]
		\centering
		
		\begin{subfigure}{0.4\textwidth}
			\centering
			\includegraphics[width=\textwidth]{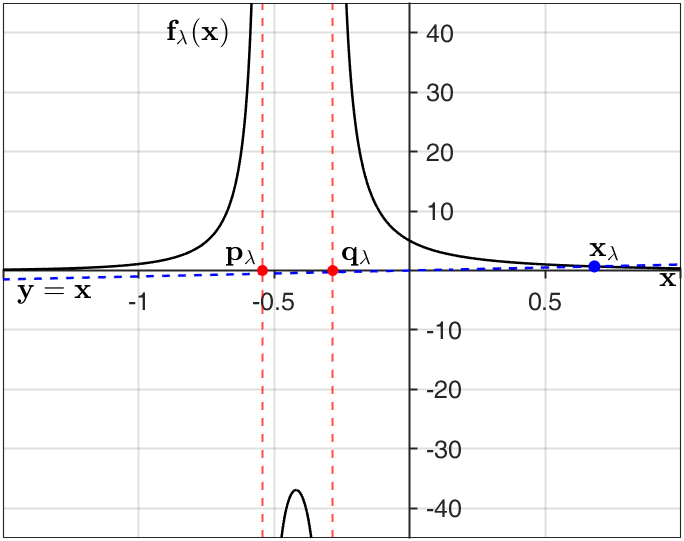}
			\caption{Graph of $f_{-0.8}(x)$}
			\label{fig:one}
		\end{subfigure}
		%\hfill
		\begin{subfigure}{0.4\textwidth}
			\centering
			\includegraphics[width=\textwidth]{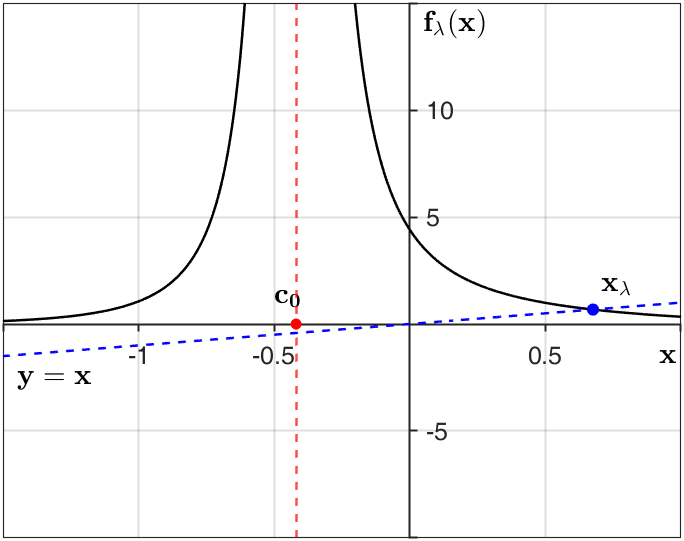}
			\caption{Graph of $f_{-0.772914479}(x)$}
			\label{fig:two}
		\end{subfigure}
		%\hfill
		\begin{subfigure}{0.4\textwidth}
			\centering
			\includegraphics[width=\textwidth]{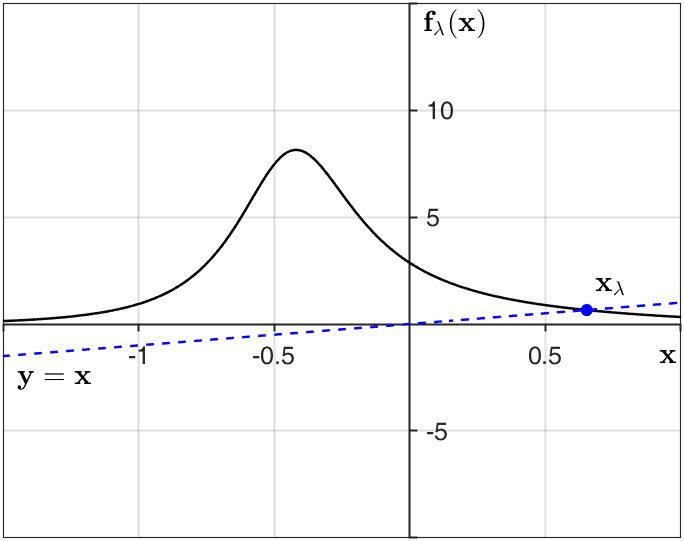}
			\caption{Graph of $f_{-0.65}(x)$}
			\label{fig:three}
		\end{subfigure}
		
		\caption{Graphs of $f_\lambda$ for $\lambda=-0.8$, $-0.772914479$, and $-0.65$ are shown in $(a)$, $(b)$, and $(c)$, respectively. In each case, the positive fixed point is denoted by $x_\lambda$, while the poles in $(a)$ and $(b)$ are indicated by red dots. There is no pole in Case $(c)$.}
		\label{fig:threeplots}
	\end{figure}

	\begin{proof}
		Let $H(x)=e^{x^2}+x$, $x\in\mathbb{R}$. Then $f_\lambda(x)=\frac{1}{H(x)+\lambda}$ and a real pole of $f_\lambda$ is a real solution of
		$H(x)=-\lambda$. Also we have $H'(x)=2xe^{x^2}+1=\Psi(x)$ by Equation (\ref{Formula H lambda}). By our earlier discussion (on page 5), $\Psi$ has a unique zero, and that is at $c_0$. Therefore, $H$ is strictly decreasing on $(-\infty,c_0)$ and strictly increasing on $(c_0,\infty)$. Hence, the pole at $c_0$ is the unique global minimum of $H$. Further, it is easy to see that
		$\lim_{x\to\pm\infty}H(x)=+\infty$. Also, note that $-H(c_0)=-e^{c_0^2}-c_0=\frac{1}{2c_0}-c_0$ which is nothing but $\lambda_0$.

		\begin{enumerate}
			\item  If $\lambda<\lambda_0$ then
			$-\lambda_0=H(c_0)<-\lambda$.
			Since $H$ is strictly decreasing on $(-\infty,c_0)$ and
			$\lim_{x\to-\infty}H(x)=+\infty$, the Intermediate Value Theorem implies that there exists a unique point
			$p_\lambda\in(-\infty,c_0)$ such that
			$H(p_\lambda)=-\lambda$.
			Similarly, since $H$ is strictly increasing on $(c_0,\infty)$ and
			$\lim_{x\to+\infty}H(x)=+\infty$, there exists a unique point
			$q_\lambda\in(c_0,\infty)$ such that
			$H(q_\lambda)=-\lambda$.
			Thus, $p_\lambda$ and $q_\lambda$ are the two real poles of $f_\lambda$ with $p_\lambda<c_0<q_\lambda$.
			
			If $\lambda<-1$, then
			$-\lambda>1=H(0)$. Since $H$ is strictly increasing on $(c_0,\infty)$, it follows that
			$q_\lambda>0$. If $\lambda=-1$, then $-\lambda=1=H(0)$, and hence
			$q_\lambda=0$. Finally, if $\lambda\in(-1,\lambda_0)$, then
			$-\lambda<1=H(0)$. Since $H$ is strictly increasing on $(c_0,\infty)$ and
			$H(q_\lambda)=-\lambda<H(0)$, we necessarily have
			$q_\lambda<0$. This gives that
			$q_\lambda<0$.
			\item  If $\lambda=\lambda_0$, then the proof directly follows from Proposition \ref{Multiple pole}.

			\item  If $\lambda>\lambda_0$, then $H(c_0)>-\lambda$, and the equation $H(x)=-\lambda$ has no real solution. Therefore, $f_\lambda$ does not have any real pole.
			%		Thus, for $\lambda<\lambda_0$, the two real poles satisfy
			%		$p_\lambda<c_0<q_\lambda$, with the position of $q_\lambda$ relative to $0$ determined by whether $\lambda>-1$, $\lambda=-1$, or $\lambda<-1$. 
		\end{enumerate}
		Graphs of $f_\lambda$, demonstrating the above three situations, are given in Figure \ref{fig:threeplots}. 	
	\end{proof}

	\begin{Remark}\label{f is decreasing}
		Since $f'_\lambda(x)=-\frac{H'_\lambda(x)}{(H_\lambda(x))^2}$ and by earlier discussion $H_\lambda'(x)<0$ on $(-\infty, c_0)$ and $H_\lambda'(x)<0$ on $(c_0,+\infty)$. Thus, for $\lambda> \lambda_0$, $f_\lambda$ is strictly decreasing on $(-\infty,c_0)$ and strictly increasing on $(c_0,\infty)$. Moreover, $f_\lambda(x)\to 0$ as $x\to\pm \infty$.
	\end{Remark}
	
	In order to present the next few lemmas, recall $L, G$ and $M$ from Equation (\ref{Defining functions}), (\ref{Formula of G}) and (\ref{Formula of M}). Here it is important to mention that $x^*$ and $x^{**}$ are unique positive solutions of $G(x)=1$ and $M(t)=1$, respectively, as mentioned in the introduction.
	\par Since $G'(x)=2x+6x^2e^{x^2}+4x^4e^{x^2}>0$ for $x>0$, $G(0)=0$ and $\lim_{x\to+\infty}G(x)=\infty$, there is a unique solution of $G(x)=1$ on $(0,\infty)$. Therefore, $x^*$ is unique and numerically, $x^*\approx0.60409156$. On the other hand, $M$ is strictly increasing on $(0,\infty)$, $\lim_{t \to 0^+}M(t)=0$ and $\lim_{t \to +\infty}M(t)=+\infty$. Thus, $x^{**}$ is unique and numerically $x^{**}\approx 0.639209$ and hence $-x^{**}<c_0$. Therefore, 
	\begin{equation}\label{M inequality}
		M(t)>1~\mbox{for all}~t>x^{**}~\mbox{and}~M(t)<1~\mbox{for all}~0<t<x^{**}.
	\end{equation}

	\par Numerically, $\lambda^*\approx-0.38912166$ and $\lambda^{**}\approx-2.337525$. For later use, observe that \begin{equation}\label{lambda inequality}
		-1<\lambda_0<\lambda^*.
	\end{equation}
	\par
\begin{figure}[ht]
		\centering
		
		\begin{subfigure}{0.4\textwidth}
			\centering
			\includegraphics[width=\textwidth]{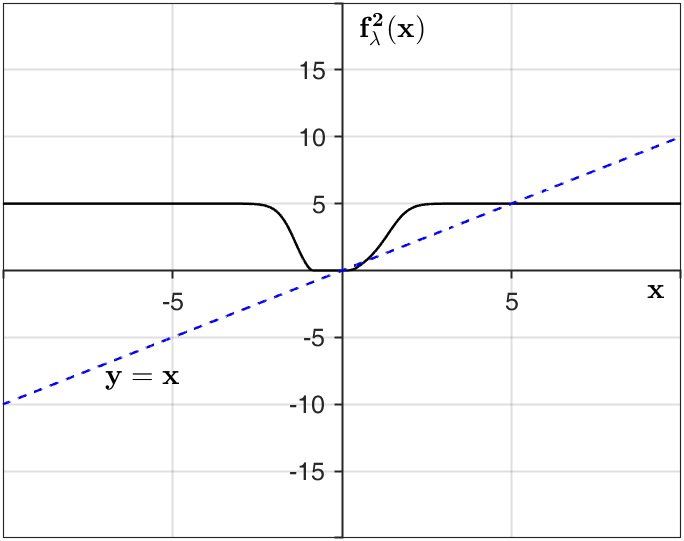}
			\caption{Graph of $g(x)$ for $\lambda=-0.8$}
			\label{fig:1}
		\end{subfigure}
		%\hfill
		\begin{subfigure}{0.4\textwidth}
			\centering
			\includegraphics[width=\textwidth]{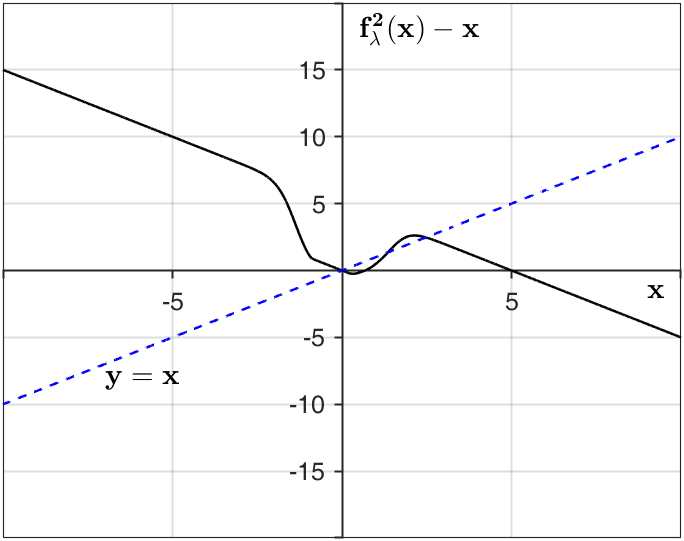}
			\caption{Graph of $F(x)$ for $\lambda=-0.8$}
			\label{fig:2}
		\end{subfigure}
		%\hfill
		\begin{subfigure}{0.4\textwidth}
			\centering
			\includegraphics[width=\textwidth]{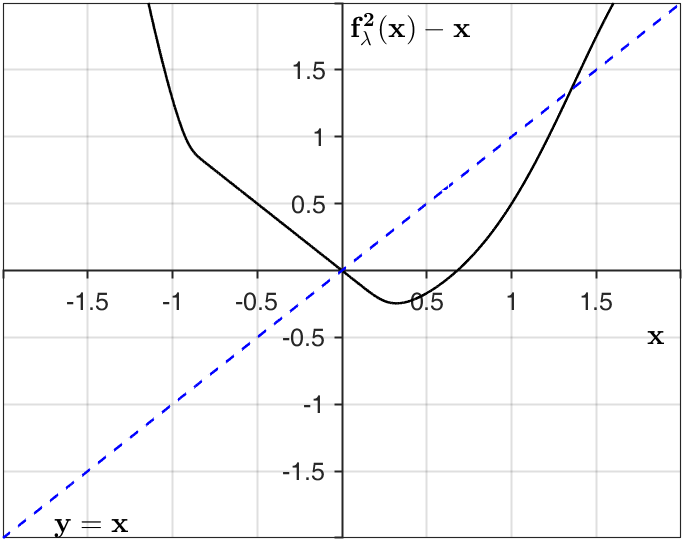}
			\caption{Zoom of the graph $F(x)$ for $\lambda=-0.8$}
			\label{fig:3}
		\end{subfigure}
		
		\caption{For $\lambda=-0.8$, the plots of $g$, $F$, and the corresponding zoomed-in plot of $F$ near the origin are shown in $(a)$, $(b)$, and $(c)$, respectively.}
		\label{fig:Allplots}
	\end{figure}

 We make the following useful observation from the above discussion.
	\begin{Observation}\label{Observation on L}
		$L$ is strictly increasing on $(-\infty,-x^{**}]$ and strictly decreasing on $[-x^{**},0)\cup(0,\infty)$. Moreover. $L(x)\to-\infty$ as $x\to-\infty$ or $x\to+\infty$ or $x\to 0^-$ and $L(x)\to+\infty$ as $x\to 0^+$.
	\end{Observation}
	\begin{proof}
		Since $L'(x)=-x^{-2}-1-2xe^{x^2}<0$ for $x>0$, we have $L$ is strictly decreasing on $(0,\infty)$. For $x<0$ putting $x=-t$, we have $$L'(-t)=-t^{-2}-1+2te^{t^2}=\frac{(2t^3e^{t^2}-t^2-1)}{t^2}=\frac{(1+t^2)(M(t)-1)}{t^2}.$$ By (\ref{M inequality}), it follows that $L'(-t)\leq 0$ if $t\in(0,x^{**}]$ and $L'(-t)\geq 0$ if $t\in[x^{**},\infty)$. Changing the variable from $t$ to $x$ consequently we have, $L$ is strictly increasing on $(-\infty,-x^{**}]$, strictly decreasing on $[-x^{**},0)$. The rest follows directly from the definition of $L$.
	\end{proof}
	The following lemma gives a parameter range for which $f_\lambda$ has a fixed point and two periodic points.
	\begin{lemma}\label{Attracting fx points}
		The following statements hold:
		\begin{enumerate}
			\item For each $\lambda\in\mathbb{R}$, the function $f_\lambda$ has a unique positive fixed point $x_\lambda$.
			\item The fixed point $x_\lambda$ is attracting, neutral or repelling if and only if $\lambda>\lambda^*$ $\lambda=\lambda^*$ or $\lambda<\lambda^*$ respectively.
			
			\item A negative real fixed point of $f_\lambda$ is  attracting, neutral or repelling if and only if $\lambda<\lambda^{**}$, $\lambda=\lambda^{**}$ or $\lambda>\lambda^{**}$ respectively.
			\item If $\lambda<\lambda^*$, then $f_\lambda$ has a $2$-periodic cycle $\{a_\lambda,b_\lambda\}$ in $(0,\infty)$ satisfying $0<a_\lambda<x_\lambda<b_\lambda$.
		\end{enumerate}
	\end{lemma}	
	\begin{proof}
		\begin{enumerate}
			\item 	A fixed point $x$ of $f_\lambda$ is a solution of $L(x)=\lambda$. By Observation \ref{Observation on L}, $L$ is strictly decreasing on $(0,\infty)$,
			$\lim_{x\to0^+}L(x)=+\infty$ and $\lim_{x\to+\infty}L(x)=-\infty$.
			Hence, for each $\lambda\in\mathbb{R}$, $L(x)=\lambda$ has a unique solution $x_\lambda$ in $(0,\infty)$. Thus, $x_\lambda$ is a unique positive fixed point of $f_\lambda$.
			\item Note that if $x$ is a fixed point of $f_\lambda$ then $|f'_\lambda(x)|=|-(x^2+2x^3e^{x^2})|$. Thus, $x$ is attracting if and only if $|-(x^2+2x^3e^{x^2})|<1$. Since $x=0$ is not a fixed point of $f_\lambda$ for all $\lambda$, we consider two cases.
			\par  If $x\geq x^*$,  $|G(x)|=|f'_\lambda(x)|=|-(x^2+2x^3e^{x^2})|\geq 1$ as $G$ is a strictly increasing function on $(0,\infty)$ and $G(x^*)=1$. Therefore, $x$ is a positive attracting fixed point of $f_\lambda$ if and only if  $0<x<x^*$. Since $L$ bijectively maps $(0,x^*)$ onto $(L(x^*),+\infty)=(\lambda^*,+\infty)$, it follows that $x$ is an attracting fixed point if and only if $\lambda>\lambda^*$.
			\par Similarly, it is easy to see that neutral or repelling if and only if $\lambda=\lambda^*$ or $\lambda<\lambda^*$ respectively.
			\item \par If $x$ is a negative fixed point we put $x=-t$ where $t>0$. We claim that $f'_\lambda(-t)=-(t^2-2t^3e^{t^2})=t^2(2te^{t^2}-1)>-1$ for all $t>0$. Indeed, if $2te^{t^2}\geq 1$ then $t^2(2te^{t^2}-1)\geq 0>-1$. On the other hand, if $2te^{t^2}< 1$ then $2t<1$ and hence, $t^2(2te^{t^2}-1)>-t^2>-\frac{1}{4}>-1$. Now attracting condition gives that $|f'_\lambda(-t)|<1$, i.e., $2t^3e^{t^2}<1+t^2$. Since by the earlier discussion $x^{**}$ is the unique positive solution of $M(t)=1$ and $M$ is strictly increasing on $(0,\infty)$, it follows that $|f'_\lambda(-t)|=|t^2(2te^{t^2}-1)|<1$ if and only if $0<t<x^{**}$. Denote $\phi(t)=L(-t)=-\frac{1}{t}+t-e^{t^2}$ and hence $\phi'(t)=\frac{1}{t^2}+1-2te^{t^2}=\frac{1-t^2(2te^{t^2}-1)}{t^2}$. Since for $t\in (0,x^{**})$, $t^2(2te^{t^2}-1)<1$, it follows that $\phi'(t)>0$ on $(0,x^{**})$, giving that $\phi$ is strictly increasing on $(0,x^{**})$. Moreover, $\lim_{t \to 0^+}\phi(t)=-\infty$. Therefore, $\phi$ maps $(0,x^{**})$ bijectively onto $(-\infty, \phi(x^{**}))=(-\infty, L(-x^{**}))=(-\infty,\lambda^{**})$, it implies that $x=-t$ is an attracting fixed point if and only if $\lambda<\lambda^{**}$.
			\par Neutral and repelling cases can be dealt with similar lines.
			\item 	Letting $g=f_\lambda^2$ and $F(x)=g(x)-x$, it is easy to see that $f_\lambda(0)>f^2_\lambda(0)=g(0)$ as $f_\lambda(0)>0$ and $f_\lambda$ is decreasing on $(0,f_\lambda(0))$ (graphs of $g$ and $F$ are demonstrated for $\lambda=-0.8$ in Figure \ref{fig:Allplots}). Therefore, $F(0)=g(0)>0$, while $F(x_\lambda)=0$. As $x_\lambda$ is repelling for $\lambda<\lambda^*$, we have $g'(x_\lambda)=\left(f_\lambda'(x_\lambda)\right)^2>1$.
			Thus, $F'(x_\lambda)=g'(x_\lambda)-1>0$, and consequently $F(x)<0$ for all $x<x_\lambda$ sufficiently close to $x_\lambda$. Since $F(0)>0$, by the Intermediate Value Theorem, there exists $a_\lambda\in(0,x_\lambda)$ such that $F(a_\lambda)=0$, that is, $g(a_\lambda)=a_\lambda$. Since $a_\lambda\neq x_\lambda$, we have $b_\lambda:=f_\lambda(a_\lambda)\neq a_\lambda$. Moreover, since $f_\lambda$ is strictly decreasing and $a_\lambda<x_\lambda$, we obtain $b_\lambda=f_\lambda(a_\lambda)>f_\lambda(x_\lambda)=x_\lambda$. Thus, $\{a_\lambda,b_\lambda\}$ is a $2$-cycle with $0<a_\lambda<x_\lambda<b_\lambda$.
		\end{enumerate}	
	\end{proof}

	\begin{Remark}\label{No real att fx point}
		If $\lambda\in[\lambda^{**},\lambda^{*}]$, then $f_\lambda$ has no real attracting fixed point. 
	\end{Remark}
	\begin{Remark}\label{Parabolic fx point}
		Since $G(x^*)=-1$, for $x_\lambda=x^*$ we have $f'_\lambda(x_\lambda)=-(x_\lambda^2+2x_\lambda^3e^{x_\lambda^2})=-G(x^*)=-1$. This shows that $x^*$ is a parabolic fixed point of $f_{\lambda^*}$ for $x_\lambda=x^*$. Similarly, $x^{**}$ is a parabolic fixed point of $f_{\lambda^{**}}$ as $f'_\lambda(-x^{**})=-({x^{**}}^2-2{x^{**}}^3e^{{x^{**}}^2})=1$.
	\end{Remark}
	\par Next lemma reveals more information about fixed points and their natures for $\lambda<\lambda^{**}$. We recall the notion of the basin of an attracting and parabolic fixed point. 
	
	\par The \emph{attracting basin} of an attracting fixed point $z_0$ is defined by the set
	$\{z\in\mathbb{C}: f_\lambda^n(z)\to z_0
	\text{~as~}n\to\infty\}$. The immediate attracting basin of $z_0$ is the connected component of the above-mentioned set containing $z_0$. Similarly, the \emph{parabolic basin} of a parabolic fixed point $z_0$ is defined in the same way. An attracting petal at the parabolic fixed point $z_0$ is a sufficiently small, simply connected domain $P$ having $z_0$ on its boundary such that $f(P)\subset P$ and $f^n(z)\to z_0$ as $n\to\infty$ for every $z\in P$. The \emph{immediate parabolic basin} associated with $z_0$ is the connected component of the parabolic basin that contains an attracting petal at $z_0$ (see \cite{Berg 1993} for more details). 
	
	For the next lemma, recall that for each real $\lambda$, the unique positive fixed point of $f_\lambda$ is denoted by $x_\lambda$.
	
	\begin{lemma}\label{Attr fx point for neg lambda}The following statements hold.
		\begin{enumerate}
			\item If $\lambda<\lambda^{**}$, then $f_\lambda$ has exactly three real fixed points say $x_0,x_1$ and $x_\lambda$ satisfying $x_0<-x^{**}<x_1<0<x_\lambda$. Moreover, $x_1$ is attracting and $x_0$, $x_\lambda$ are repelling. Further, $0$ lies in the immediate attracting basin of $x_1$.
			\item If $\lambda=\lambda^{**}$, then $f_\lambda$ has exactly two real fixed points $x^{**}$ and $x_\lambda$. Moreover, $x^{**}$ is parabolic and $x_\lambda$ is repelling. Further, $0$ lies in the immediate parabolic basin of $x^{**}$.
		\end{enumerate}
	\end{lemma}
	\begin{proof}
		\begin{enumerate}
			\item Since by Observation \ref{Observation on L} on $(-\infty,-x^{**})$, $L$ increases strictly from $-\infty$ to $L(-x^{**})=\lambda^{**}>\lambda$, there is exactly one solution $x_0$ say of $L(x)=\lambda$. Let $x_0=-t_0$, then $t_0>x^{**}$. This gives that $f_\lambda$ has fixed point $x_0$ in $(-\infty,-x^{**})$. By Equation (\ref{Formula of M}), we write $$f'_\lambda(-t_0)=2t^3_0e^{t_0^2}-t^2_0=(1+t^2_0)M(t_0)-t^2_0=(1+t^2_0)\{M(t_0)-1\}+1.$$ Since by the first part of Inequality (\ref{M inequality}), $M(t_0)>1$ as $t_0>x^{**}$, it gives that $|f'_\lambda(-t_0)|>1$, meaning that $x_0$ is a repelling fixed point.
			
			\par Again by Observation \ref{Observation on L}, on $(-x^{**},0)$, $L$ decreases strictly from $L(-x^{**})=\lambda^{**}>\lambda$ to $-\infty$, so there is exactly one solution $x_1=$ say of $L(x)=\lambda$. Let $x_1=-t_1$, then $t_1<x^{**}$. This gives that $f_\lambda$ has fixed point $x_1$ in $(-x^{**},0)$. Again by Equation (\ref{Formula of M}), 
			\begin{equation}\label{deriv of f lambda}
				f'_\lambda(-t_1)=2t^3_1e^{t_1^2}-t^2_1=(1+t^2_1)M(t_1)-t^2_1=(1+t^2_1)\{M(t_1)-1\}+1.
			\end{equation} Since by the second part of Inequality (\ref{M inequality}), $M(t_1)<1$ as $t_1<x^{**}$, we have $(1+t^2_1)\{M(t_1)-1\}=2t^3_1e^{t_1^2}-t^2_1>-1-t_1^2>-2$ (since $0<t_1<x^{**}<1$). Thus, from Equation (\ref{deriv of f lambda}) $$f'_\lambda(-t_1)=(1+t^2_1)\{M(t_1)-1\}+1>-1.$$ This gives that $|f'_\lambda(-t_1)|<1$, meaning that $x_1$ is an attracting fixed point.
			
			Similarly, on $(0,\infty)$, $L$ decreases strictly from $+\infty$ to $-\infty$, so there is exactly one solution i.e., $x_\lambda$ by Lemma \ref{Attracting fx points}(1). As for $0<x\leq 0.7$ we have $\frac{1}{x}-x\geq 0$, so $L(x)\geq-e^{x^2}\geq-e^{0.49}>-1.7>\lambda^{**}>\lambda$.In other words, if $x\in(0,0.7)$ then $x$ can not be a fixed point of $f_\lambda$. Therefore, we must have $x_\lambda>0.7$ for all $\lambda<\lambda^{**}$. Then it is easy to observe that
			$f_\lambda'(x_\lambda)=-(x_\lambda^2+2x_\lambda^3e^{x_\lambda^2})<-(0.49+2\times0.343)=-1.176<-1$. Consequently, $x_\lambda$ is a repelling fixed point.
			
			\par It remains to prove that $0$ lies in the immediate attracting basin of $x_1$. We denote $J=[-x^{**},0]$. We first show that for each $x\in J$, $f_\lambda(x)\in J$. Recall from Equation (\ref{Formula H lambda}) and the immediate discussion of the Equation (\ref{Formula H lambda}) that $H'_\lambda(x)<0$ on $[-x^{**},c_0)$ and $0\leq H'_\lambda(x)\leq 1$ on $[c_0,0]$. Consequently, $H_\lambda$ is strictly decreasing on $[-x^{**},c_0]$ and strictly increasing on $[c_0,0]$. As $H_{\lambda^{**}}(-x^{**})=-\frac{1}{x^{**}}$ and $H_{\lambda^{**}}(0)=1+\lambda^{**}\leq -\frac{1}{x^{**}}$, we conclude that $$H_{\lambda^{**}}(x)\leq -\frac{1}{x^{**}}<-1 ~\mbox{for all}~x\in J.$$
			
			Now by the previous inequality for $\lambda<\lambda^{**}$ we write $$H_\lambda(x)=H_{\lambda^{**}}(x)+(\lambda-\lambda^{**})<H_{\lambda^{**}}(x)\leq -\frac{1}{x^{**}}.$$ So we have $$-x^{**}\leq f_\lambda(x)=\frac{1}{H_\lambda(x)}<0.$$ This implies that for all $x\in J$, $f_\lambda(x)\in J$. In fact $f_\lambda(J)\subset J$.
			
			\par Since $H_\lambda(x)<H_{\lambda^{**}}(x)<0$ on $J$, $H^2_\lambda(x)>H^2_{\lambda^{**}}(x)$. Thus, for all $x\in J$, we have
			\begin{equation}\label{H lambda inequality}
				|f_\lambda(x)|=\frac{|H'_\lambda(x)|}{H^2_\lambda(x)}<\frac{|H'_\lambda(x)|}{H^2_{\lambda^{**}}(x)}. 
			\end{equation}
			We claim that $|H'_\lambda(x)|\leq H^2_{\lambda^{**}}(x)$ for all $x\in J$. Note that on $[-x^{**},c_0]$, $|H'_\lambda(x)|=-H'_\lambda(x)$ and $-H'_\lambda(x)\geq 0$. Thus, $-H'_\lambda$ is a non-increasing function on $[-x^{**},c_0]$. Define $q(x)=\frac{-H'_\lambda(x)}{H^2_{\lambda^{**}}(x)}$. Since $H^2_{\lambda^{**}}(x)>0$ is non-decreasing, it follows that $q$ is also a non-increasing function. Therefore, $q(x)\leq q(-x^{**})=1$ for all  $x\in[-x^{**},c_0]$. On the other hand, on $[c_0,0]$ we have $0\leq H'_\lambda(x)\leq 1$ while $H^2_{\lambda^{**}}(x)>1$ by earlier discussion. Thus, our claim is proved. Therefore, from Inequality (\ref{H lambda inequality}),  we have $|f_\lambda(x)|<1$ for all $x\in J$. Since $f'_\lambda$ is continuous on the compact set $J$, letting $R:=\max_J|f'_\lambda(x)|$ we can say that $R<1$. Now using Banach fixed point theorem, for all $x,y\in J$, $$|f_\lambda(x)-f_\lambda(y)|\leq R|x-y|$$ and therefore there exists a unique fixed point (which is $x_1$ in this situation) in $J$ such that for all $x\in J$, $\lim_{n\to\infty}f^n_\lambda(0)=x_1$. Consequently, the whole interval $J$ lies in the attracting basin of the attracting fixed point $x_1$. Since $J$ is connected, $0$ lies in the immediate basin of $x_1$. This completes the proof.
			\item In this case the proof goes in the same way as earlier.
		\end{enumerate}	
	\end{proof}
		
	\par The next two lemmas prove the non-existence of two periodic points of $f_\lambda$ on $[0,\infty)$ for $\lambda\geq \lambda^*$.
	
	\begin{lemma}{(Periodic-points of $f_\lambda$)}\label{lem:no-2-cycle}
		The function $f_\lambda$ has no periodic point of period two in $[0,\infty)$ for $\lambda>\lambda^*$.
	\end{lemma}
	
	\begin{proof}
		Let $g=f_\lambda^2=f_\lambda\circ f_\lambda$. By Proposition \ref{negative_schwarzian}, $Sf_\lambda(x)<0$ and by Corollary \ref{Double Schwarzian negative}, \begin{equation}\label{SD g}
			Sf^2_\lambda(x)=Sg(x)<0 ~\mbox{for all}~ x>0.
		\end{equation}
		
		\par It is easy to see that $0$ is not a $2$-periodic point of $f_\lambda$. Assume, to the contrary, that $f_\lambda$ possesses a periodic orbit of period two. Then there exist distinct points $x,y> 0$ such that
		$f_\lambda(x_1)=x_2$ and $f_\lambda(x_2)=x_1$. Note that both $x_1,x_2$ can't be greater than (or less than) $x_\lambda$. Therefore, without loss of generality we may assume $0\leq x_1<x_\lambda<x_2$.  Hence, $g(x_1)=x_1~\mbox{and}~ g(x_2)=x_2.$ Applying Rolle's theorem, to $g(x)-x$ in $[x_1,x_2]$ we get there points
		$c_1\in(x_1,x_\lambda)$ and $c_2\in(x_\lambda,x_2)$, such that $g'(c_1)=g'(c_2)=1$.
		
		\par Since $\lambda>\lambda^*$, we have $|f_\lambda'(x_\lambda)|<1$ by Lemma \ref{Attracting fx points}(1), and hence $g'(x_\lambda)=\left(f_\lambda'(x_\lambda)\right)^2<1$. Applying Rolle's theorem once again to $g':[c_1,c_2]\to\mathbb{R}$ in $[c_1,c_2]$, we find a point $c\in(c_1,c_2)$ where the point $c$ is a local minimum of $g'$ (there can be more than one such points). Consequently, $g''(c)=0$ and, since $m$ is a local minimum of $g'$, and hence we have $g'''(c)\geq 0$. Moreover, it is easy to observe that $g'(x)>0$ for all $x\geq 0$, and in particular $g'(c)>0$. Therefore, by the definition of the Schwarzian derivative and the fact that $g''(c)=0$, we obtain $Sg(c)=\frac{g'''(c)}{g'(c)}-\frac{3}{2}\left(\frac{g''(c)}{g'(c)}\right)^2=\frac{g'''(c)}{g'(c)}\geq0$. This contradicts $Sg(x)<0$ for all $x\geq 0$ as given in Inequality (\ref{SD g}). Hence, $f_\lambda$ does not have any periodic point of period two. 
	\end{proof}
	\begin{lemma}\label{lem:zero_in_parabolic basin}
		The function $f_{\lambda^*}$ has no periodic point of period two in $[0,\infty)$.
	\end{lemma}
	
	\begin{proof}
		Clearly, the point $0$ is not a $2$-periodic point of $f_{\lambda^*}$. To proceed, suppose on the contrary  $g=f_{\lambda^*}\circ f_{\lambda^*}$ has a fixed point $y\in(0,\infty)$ that is different from $x^*$. Without loss of generality, assume that there is no fixed point of $g$ between $y$ and $x^*$ and $y>x^*$. Let $I=[x^*,y]$ and we consider $g:I\to \mathbb{R}$. Recall that $f_{\lambda^*}(x^*)=x^*$, which gives that $g(x^*)=x^*$. Further, $g'(x^*)=1$ and $g''(x^*)=f_{\lambda^*}''(x^*)f_{\lambda^*}'(x^*)^2
		+f_{\lambda^*}'(x^*)f_{\lambda^*}''(x^*)=0$. Since  by Corollary \ref{Double Schwarzian negative}, $Sg(x^*)<0$, we have $g'''(x^*)<0$. By sign preserving property, there exists $\delta>0$ such that $g'''(x)<0$ for all $x\in(x^*,x^*+\delta)=I_\delta$ say and $I_\delta\subset I$. Thus, $g''$ is strictly decreasing on $I_\delta$. Since $g''(x^*)=0$, we have $g''(x)<0$ for all $x\in I_\delta$. This implies that $g'$ is strictly decreasing on $I_\delta$. Since $g(x^*)=1$, $g'$ attains a minima say at $c$ on $I$ and obviously $g'(c)<1$.  Since $c$ is a local minima of $g'$ we must have $g''(c)=0$. Since by Corollary \ref{Double Schwarzian negative}, $Sg(c)<0$ and 
		$$Sg(c)=\frac{g'''(c)}{g'(c)}
		-\frac{3}{2}\left(\frac{g''(c)}{g'(c)}\right)^2
		=\frac{g'''(c)}{g'(c)},$$ we have $g'''(c)<0$. Consequently, there exists $\epsilon>0$ such that $g''$ is strictly decreasing on $I_\epsilon=(c-\epsilon, c+\epsilon)$. As $g''(c)=0$, we must have $g''(x)>0$ for all $x\in (c-\epsilon, c)$ and $g''(x)<0$ for all $x\in (c, c+\epsilon)$. This gives that $g'$ is strictly increasing in $(c-\epsilon, c)$ and strictly increasing in $(c, c+\epsilon)$. In other words, $c$ is a local maximum for $g'$. This leads to a contradiction to the fact that $c$ is a local minima of $g'$.
	\end{proof}
	\begin{lemma}\label{lem:zero_in_basin}
		Let $\lambda^*$ and $x_\lambda$ be defined as above. If $\lambda>\lambda^*$ then the whole real line belongs to the immediate attracting basin of $x_\lambda$. Also, the immediate parabolic basin of $f_{\lambda^*}$ corresponding to the parabolic fixed point $x_\lambda$ contains the whole real line.
	\end{lemma}
	
	\begin{proof}
		By Remark \ref{f is decreasing}, $f_\lambda$ is strictly decreasing on $(-\infty,c_0)$ and strictly increasing on $(c_0,\infty)$ and $f_\lambda(x)>0$ for all $x\in\mathbb{R}$. Then $g=f_\lambda\circ f_\lambda$ is strictly increasing function on $\mathbb{R}$ and bounded above since $f_\lambda(x)\in (0, f_\lambda(c_0)]$ for all $x\in\mathbb{R}$. Therefore, for any $x\in \mathbb{R}$, $\{g^n(x)\}_{n\geq 1}$ is an increasing sequence as well as bounded below. Hence, $\{g^n(x)\}_{n\geq 1}$ converges to a fixed point of $g$, which are either fixed points or $2$-periodic points of $f-\lambda$. Clearly, $f_\lambda$ has no negative fixed point. Also, by Lemma \ref{lem:no-2-cycle}, $f_\lambda$ has no $2$-periodic point in $[0,\infty)$. Therefore, $\{g^n(x)\}_{n\geq 1}$ converges to $x_\lambda$. In other words, for each $x\in\mathbb{R}$ $$\lim_{n\to\infty}g^n(x)=\lim_{n\to\infty}f_\lambda^{2n}(x)=x_\lambda.$$

		Therefore, by continuity of $f_\lambda$ on $\mathbb{R}$, $\lim_{n\to\infty}f_\lambda^{2n+1}(x)=f_\lambda(\lim_{n\to\infty}f_\lambda^{2n}(x))=f_\lambda(x_\lambda)=x_\lambda$. Hence, $\lim_{n\to\infty}f_\lambda^n(x)=x_\lambda$ for all $x\in \mathbb{R}$.
		
		\par By Lemma \ref{Attracting fx points}(1), $x_\lambda$ is an attracting or parabolic fixed point of $f_{\lambda}$ for $\lambda>\lambda^*$ or $\lambda=\lambda^*$ respectively. Thus, the lemma follows.
	\end{proof}
	The following proposition establishes the non-existence of real periodic points of period greater than two for $\lambda>-1$.
	\begin{Proposition}\label{No_higher_periodic_cycles}
		If $\lambda>-1$ then $f_\lambda$ has no real periodic point of period more than two.
	\end{Proposition}
	
	\begin{proof}
		First note that each pole and each of its iterated preimages can not be a periodic point of $f_\lambda$ as a periodic orbit can not intersect the backward orbit of a pole.
		
		Since $e^{x^2}+x>0$ for every $x\in\mathbb{R}$, we have $e^{x^2}+x+\lambda>-1$. If for any $x\in\mathbb{R}$, $e^{x^2}+x+\lambda>0$, then it is easy to see that for $f_\lambda(f_\lambda(x))>0$. Moreover, if for any ${x}<0$, $-1<e^{{x}^2}+{x}+\lambda<0$ holds, then $f_\lambda({x})<-1$. In this case, we claim that $f^2_\lambda({x})>0$. Let $H_\lambda(y)=e^{y^2}+y+\lambda$, $y\leq -1$. Then $H_\lambda$ is strictly decreasing in $(-\infty, -1]$ and hence $H_\lambda$ attains its minimum at $y=-1$. Therefore, $H_\lambda(y)\geq e-1-1>0$ for $y\leq -1$. Taking $y=f_\lambda({x})$ we see that $f_\lambda(f_\lambda({x}))>0$. This proves our claim. Therefore, there is no real periodic point of period greater than one in $(-\infty,0)$.

		\par  Since $f_\lambda(x)>0$ and strictly decreasing on $[0,\infty)$, it follows that $g=f_\lambda\circ f_\lambda$ maps $[0,\infty)$ into itself and is strictly increasing on $[0,\infty)$. 
		
		\par Let $x$ be a real $p$-periodic point of $f_\lambda$, i.e., $f_\lambda^p(x)=x$ for some $p>1$. Note that the iterates $g^k(x)=f_\lambda^{2k}(x)$ lie in $[0,\infty)$. Moreover,
		$$
		g^{p}(x)=f_\lambda^{2p}(x)=\bigl(f_\lambda^{p}\bigr)^2(x)=x. 
		$$
		
		We claim $g(x)=x$. Suppose $g(x)>x$. Since $g$ is increasing, applying $g$ to $g(x)>x$ gives $g^2(x)>g(x)$, and by induction we have
		$$
		x<g(x)<g^2(x)<\cdots<g^p(x).
		$$
		This leads to the contradiction that $g^p(x)=x$. The case $g(x)<x$ is similar and yields $g^p(x)<x$, leading to a contradiction. Therefore, $g(x)=x$, i.e.,
		$f_\lambda^2(x)=x$. Consequently, $f_\lambda$ has no real periodic point of period more than $2$.
	\end{proof}
	\begin{Remark}\label{Period at most two}
		From Proposition \ref{No_higher_periodic_cycles} it follows that, for $\lambda> -1$, every real periodic orbit of $f_\lambda$ has period either $1$ or $2$. However, for other parameter values of $\lambda$, it is possible that $f_\lambda$ has periodic points of period more than $2$. This can be seen in Theorem \ref{Thm 3 periodic}.
	\end{Remark}
	\section{Proofs}\label{Dynamics:Fatou set}
	In this section, we investigate the existence of infinitely connected periodic Fatou components, which may be invariant or non-invariant depending on the parameter $\lambda$. We also study the associated Julia sets and examine the possibility of the existence of other Fatou components.

	We need the following lemmas in order to prove Theorem \ref{Totally dis Julia set}.
	
	\begin{lemma}
		Let $D=\{z\in\mathbb C:|z|<\frac{2}{3}\}$ and denote $H(z)=e^{z^2}+z$ and $
		K=\left\{z\in\mathbb C:|z|=\frac{2}{3},\
		|\Im(H(z))|\leq \frac{3}{2}\right\}
		$. Then
		\begin{enumerate}
			\item for $\lambda>0$, $f_\lambda(D)\subset D$ if and only if $\lambda\geq \max_{z\in K}
			\left\{
			-\Re (H(z))
			+\sqrt{\frac{9}{4}-(\Im (H(z)))^2}
			\right\}$,
			\item for $\lambda<0$, $f_\lambda(D)\subset D$ if and only if $\lambda\leq-\frac{13}{6}-e^{\frac{4}{9}}$.
		\end{enumerate}
	\end{lemma}
	\begin{proof}
		\begin{enumerate}	
			\item First we derive two inequalities those are to be used soon. Denote $H_\lambda(z)=e^{z^2}+z+\lambda$. As $H_\lambda(z)=H(z)+\lambda$, for $|z|=\frac{2}{3}$ we write
			$$|H_\lambda(z)|^2-\frac{9}{4}=\lambda^2+2a\lambda+(\Re (H(z)))^2+(\Im (H(z)))^2-\frac{9}{4}.$$ When $|\Im (H(z))|\leq \frac{3}{2}$, the above equation can be written as $$|H_\lambda(z)|^2-\frac{9}{4}=(\lambda-l(z))(\lambda-u(z))$$ where $$u(z)=-\Re (H(z))+\sqrt{\frac{9}{4}-(\Im (H(z)))^2}$$ and $$l(z)=-\Re (H(z))-\sqrt{\frac{9}{4}-(\Im (H(z)))^2}.$$ Hence for $z\in K$,
			\begin{equation}\label{Greater than iff}
				|H_\lambda(z)|\geq \frac{3}{2}~\mbox{if and only if}~ \lambda\ge u(z)\ \text{or}\ \lambda\leq l(z)
			\end{equation}
			and  
			\begin{equation}\label{Less than iff}
				|H_\lambda(z)|<\frac{3}{2}~\mbox{if and only if}~l(z)<\lambda<u(z).
			\end{equation}

			Clearly $K$ is compact and $K\neq \emptyset$.
			Note that the function
			$z\mapsto-\Re (H(z))+\sqrt{\frac{9}{4}-(\Im (H(z)))^2}$
			is continuous on $K$. Therefore,
			the maximum on $K$ exists and we denote it by $\lambda^+$ as mentioned in Equation (\ref{lambda plus}). Numerically, 	\begin{equation*}
				\lambda^+=\max_{z\in K}\left\{-\Re (H(z))+\sqrt{\frac{9}{4}-(\Im (H(z)))^2}\right\}
				\approx 1.087096881>1.
			\end{equation*}
			\par We claim that for each $\lambda\geq \lambda^+$ and for each $z$ with $|z|=\frac{2}{3}$, $|H_\lambda(z)|\geq \frac{3}{2}$.  If for $z$ with $|z|=\frac{2}{3}$, $|\Im (H(z))|\geq \frac{3}{2}$, then
			$$
			|H_\lambda(z)|\geq|\Im H_\lambda(z)|
			=|\Im (H(z))|\geq \frac{3}{2}.
			$$
			On the other hand, if $|\Im H(z)|<\frac{3}{2}$, then, by the definition of $\lambda^+$, we have
			$$
			\lambda\geq\lambda^+
			\geq-\Re (H(z))+\sqrt{\frac{9}{4}-(\Im (H(z)))^2}.
			$$
			Consequently, by Inequality (\ref{Greater than iff}),
			$|H_\lambda(z)|\geq \frac{3}{2}$.
			Thus, in either case, $|H_\lambda(z)|\geq \frac{3}{2}$ for $z$ with $|z|=\frac{2}{3}$.
			
			\par Next, we show that for each $\lambda\geq \lambda^+>1$, $H_\lambda$ has no zeros in $D$. Suppose, to the contrary, that $H_\lambda(z)=0$ for some
			$z=x+iy\in D$. Then $e^{z^2}+z+\lambda=0$ and taking real parts yields $\lambda=-e^{x^2-y^2}\cos(2xy)-x$. Since $|z|<\frac{2}{3}$, we have
			$|2xy|\le x^2+y^2=|z|^2<\frac{4}{9}<\frac{\pi}{2}$.
			Consequently, $\cos(2xy)>0$. So we have,
			$e^{x^2-y^2}\cos(2xy)>0$ and therefore
			$\lambda=-e^{x^2-y^2}\cos(2xy)-x<-x\leq |x|<\frac{2}{3}<1$,
			which contradicts $\lambda>1$. Thus, $H_\lambda$ has no zero in $D$ for every $\lambda\geq \lambda^+$. 
			
			Therefore, for each $\lambda\geq \lambda^+$, $f_\lambda=\frac{1}{H_\lambda}$ is holomorphic on $D$. Furthermore, the
			boundary estimate gives $|f_\lambda(z)|\leq \frac{2}{3}$ on $|z|=\frac{2}{3}$. Thus, by the maximum modulus principle, since $f_\lambda$ is non-constant,
			$|f_\lambda(z)|<\frac{2}{3}~\mbox{for all}~z\in D,$
			and therefore $f_\lambda(D)\subset D$.
			
			\par For the other direction, suppose $0<\lambda<\lambda^+$. Let $z_*$ be a point where the maximum defining $\lambda^+$ is attained. In other words, $\lambda^+=-\Re (H(z_*))+
			\sqrt{\frac{9}{4}-(\Im (H(z_*)))^2}$.
			Moreover, numerically, 
			$$-\Re (H(z_*))+
			\sqrt{\frac{9}{4}-(\Im (H(z_*)))^2}<0.$$
			Thus, for $0<\lambda<\lambda^+$, from Inequality (\ref{Less than iff}), we have
			$$|H_\lambda(z_*)|<\frac{3}{2}.$$ By continuity, there are points $z\in D_\lambda$ sufficiently close to $z_*$ for which $|H_\lambda(z)|<\frac{3}{2}$. Hence, $|f_\lambda(z)|>\frac{2}{3}$, and the assumption fails. 
			
			\item Put $t=-\lambda>0$ and
			$H_t(z)=e^{z^2}+z-t$, so that $f_\lambda=\frac{1}{H_t}$. Clearly, $H_t$ has no zero in $D$. Note that $f_\lambda(D)\subset D$ holds if and only if
			$H_t$ has no zero in $D$ and
			$|H_t(z)|>\frac{3}{2}$ for $|z|<\frac{2}{3}$.
			\par First, suppose that $t\geq \frac{13}{6}+e^{\frac{4}{9}}$. Then for $|z|<\frac{2}{3}$, we have
			$$|H_t(z)|=|e^{z^2}+z-t|\geq t-|e^{z^2}|-|z|=t-e^{\Re(z^2)}-|z|>t-e^{\frac{4}{9}}-\frac23\geq \frac{3}{2}.
			$$ Therefore, $H_t$ has no zero in $D$ for $t\geq \frac{13}{6}+e^{\frac{4}{9}}$.
			Consequently, $|f_\lambda(z)|=\frac1{|H_t(z)|}<\frac{2}{3}
			~\mbox{for all}~|z|<\frac{2}{3}.$
			Thus, $f_\lambda(D)\subset D$.
			
			\par Suppose that for some $\lambda<0$, $f_\lambda(D)\subset D$. To show that $t\geq-\frac{13}{6}-e^{\frac{4}{9}}$. On the contrapositive, it is enough to show that if $0<t<\frac{13}{6}+e^{\frac{4}{9}}$ then $f_\lambda(D)\not\subset D$. In order to do so, we distinguish two cases.
			
			\par  If $0<t\leq \frac{5}{2}$, then $|H_t(0)|=|1-t|\leq\frac{3}{2}$. In particular, if $t=1$, then $H_t(0)=0$, so $f_\lambda$ has a pole at $0$. If $t\neq 1$, then $|f_\lambda(0)|=\frac{1}{|1-t|}\geq\frac{2}{3}$.
			Thus, the assumption $f_\lambda(D)\subset D$ fails.
			
			\par If $\frac{5}{2}<t<\frac{13}{6}+e^{\frac{4}{9}}$ then $
			H_t\left(\frac{2}{3}\right)
			=e^{\frac{4}{9}}+\frac{2}{3}-t<0
			$, because $t>\frac{5}{2}>\frac{2}{3}+e^{\frac{4}{9}}$.
			Moreover,
			$$\left|H_t\left(\frac{2}{3}\right)\right|
			=t-e^{\frac{4}{9}}-\frac{2}{3}<\frac{3}{2}.$$
			By continuity of $H_t$ along the real axis, there exists
			$\tilde x\in(0,\frac{2}{3})$ sufficiently close to $\frac{2}{3}$ such that $|H_t(\tilde x)|<\frac{3}{2}$.
			Hence $|f_\lambda(\tilde x)|>\frac{2}{3}$, and hence the assumption fails.
		\end{enumerate}
	\end{proof}
	
	\par Numerically, $-\frac{13}{6}-e^{\frac{4}{9}}\approx-3.7263$ and we denote $\lambda^-=-\frac{13}{6}-e^{\frac{4}{9}}$ as mentioned in the introduction. Further, note that $\lambda^-<-\frac{3}{2}-\lambda_0<0<\frac{3}{2}-\lambda_0<\lambda^+$. Therefore, the following two remarks are important.
	\begin{Remark}\label{D in Fatou set}
		Since $f_\lambda(D)$ is contained in $D$ for each $\lambda\in (-\infty, \lambda^-]\cup[\lambda^+,+\infty)$, by the Fundamental normality Test we have, $\{f^k_\lambda\}_{k\geq 0}$ is normal in $D$. Consequently, the Fatou set of $f_\lambda$ contains $D$ when ever $\lambda\in (-\infty, \lambda^-]\cup[\lambda^+,+\infty)$.
	\end{Remark}
	\begin{Remark}\label{Remark on both lambda}
		If $\lambda\in (-\infty, \lambda^-]\cup[\lambda^+,+\infty)$, then by Proposition \ref{critical_values_bound}, all the critical values of $f_\lambda$ are contained in the disk $D$.
	\end{Remark}

	\par Now, according to the values of $\lambda^-,\lambda^+,\lambda^{**}$ and $\lambda^*$ as mentioned earlier at relevant places, we recall those collectively and present them by the following inequality. $$\lambda^-<\lambda^{**}<-\frac{3}{2}-\lambda_0<-1<\lambda^*<0<\frac{3}{2}-\lambda_0<\lambda^+.$$

\begin{figure}[ht]
		\centering	
		\begin{subfigure}{0.48\textwidth}
			\centering
			\includegraphics[width=\textwidth]{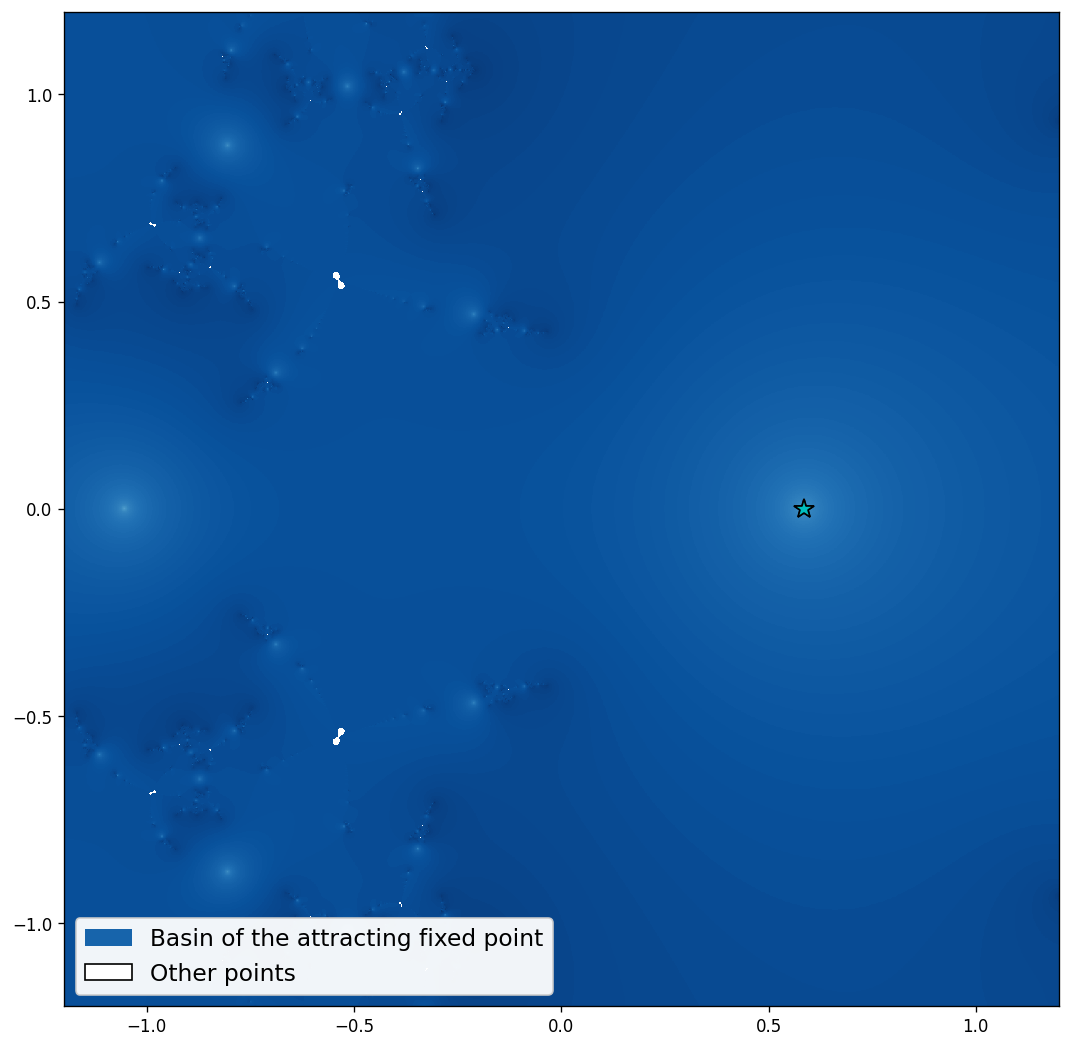}
			\caption{Attracting domain for $\lambda=-0.28$}
			\label{fig:attracting}
		\end{subfigure}
		%\hfill
		\begin{subfigure}{0.485\textwidth}
			\centering
			\includegraphics[width=\textwidth]{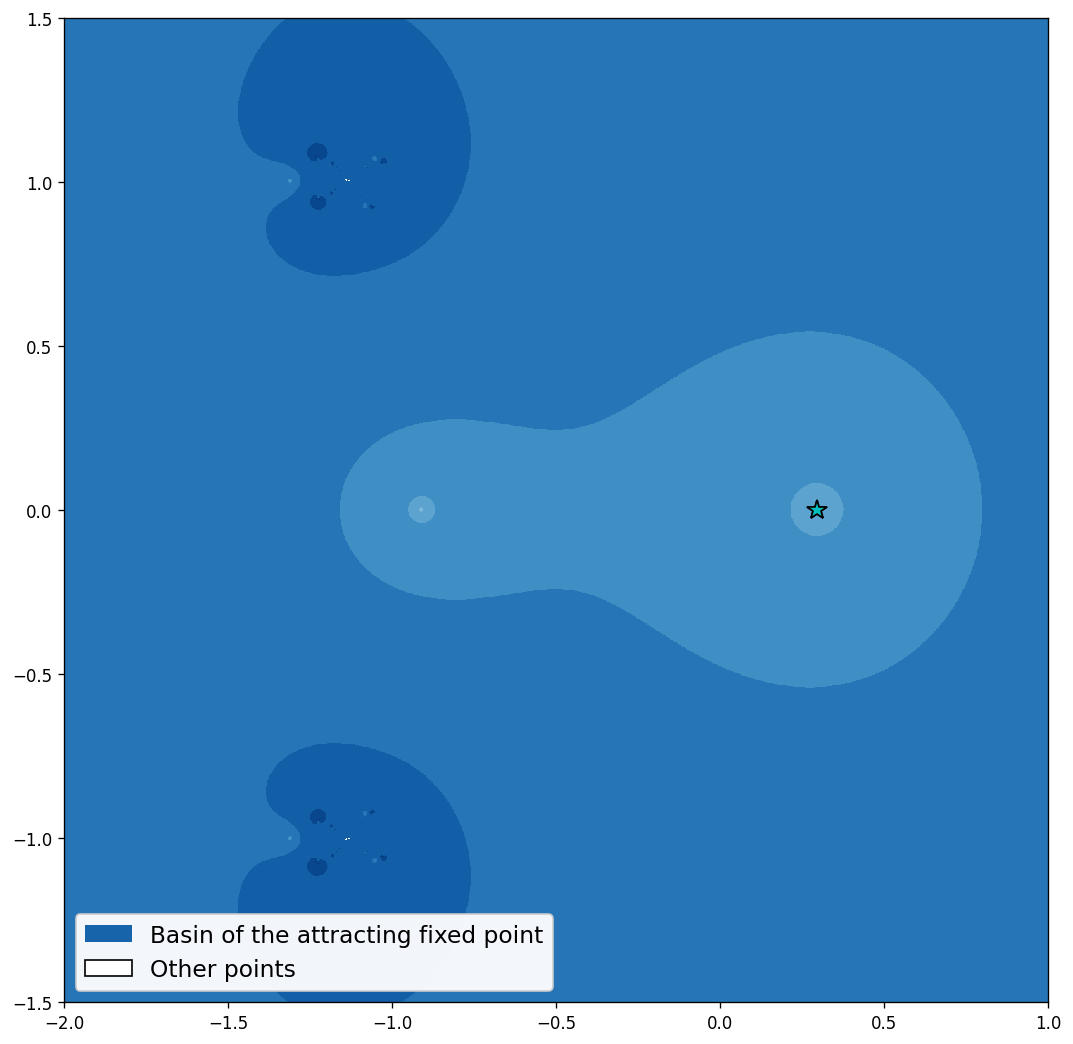}
			\caption{Attracting domain for $\lambda=2$}
			\label{fig:attracting zoom}
		\end{subfigure}
		\caption{The blue region in both the pictures represent the infinitely connected unbounded attracting domain corresponding to the attracting fixed point $x_\lambda$, marked by green `Star'. Picture $(a)$ stands for $\lambda=-0.28$ where the Julia set is not necessarily totally disconnected but for $\lambda=2$ in Picture $(b)$ the Julia set is totally disconnected.}
		\label{fig:Attracting basin}
	\end{figure}

	\begin{proof}[\bf{Proof of Theorem \ref{Totally dis Julia set}}]
		\begin{enumerate}
			\item First note that $f_\lambda$ has the bov at $0$ by Remark \ref{BOV}. For $\lambda\in(-\infty, \lambda^{**})$, by Lemma \ref{Attr fx point for neg lambda}(1), the bov $0$ lies in an attracting domain $U$ say corresponding to the attracting fixed point $x_1$. Again, from Lemma \ref{Totally disconnected Julia set}, it follows that $U$ is completely invariant. Consequently, by Lemma \ref{Infinitely connected}, it follows that $U$ is infinitely connected. 
			\par  Since by Remark \ref{D in Fatou set} and \ref{Remark on both lambda}, all the critical values of $f_\lambda$ are compactly contained in the Fatou component containing the bov $0$, by applying Lemma \ref{Totally disconnected Julia set}, we have that
			the Julia set of $f_\lambda$ is totally disconnected. This implies that $U$ is the only Fatou component.
			
			\item By Lemma \ref{Attracting fx points}(2) and \ref{lem:zero_in_basin}, similar lines of the above discussion give that the Fatou set of $f_\lambda$ has an infinitely connected attracting domain $U$, say corresponding to the fixed point $x_\lambda$. Again, by Remark \ref{D in Fatou set} and \ref{Remark on both lambda}, the Julia set of $f_\lambda$ is totally disconnected, giving that $U$ is the only Fatou component.
			\item If $\lambda=\lambda^*$, by Lemma \ref{Attracting fx points}(2) and Remark \ref{Parabolic fx point}, similar lines of the above discussion give that the Fatou set of $f_\lambda$ has an infinitely connected parabolic domain $U$, say corresponding to the fixed point $x_\lambda$.
			\par Similarly, when $\lambda=\lambda^{**}$, by Lemma \ref{Attr fx point for neg lambda}(2), the conclusion follows.
		\end{enumerate}
	\end{proof}
	A figure of the attracting basins for $\lambda=-0.28$ and $\lambda=2$ is presented in Figure \ref{fig:Attracting basin}.

	\par From Theorem \ref{Totally dis Julia set} we see that for some parameter values of $\lambda$, the Fatou set of  $f_\lambda$ is a single component and the Julia set is totally disconnected. This is a simple situation, and it gives rise to the following question.
	
	\begin{question}
		Characterize all parameter values of $\lambda$ for which $f_\lambda$ has a single infinitely connected Fatou component containing the bov $0$.
	\end{question}

	Now we present the proof of Theorem \ref{zero_attracting_2cycle}.
	
	\begin{proof}[\bf{Proof of Theorem \ref{zero_attracting_2cycle}}]
		By Lemma \ref{Attracting fx points}(4), for $\lambda<\lambda^*$, there is a $2$-periodic cycle 
		$\{a_\lambda,b_\lambda\}$ of $f_\lambda$ in $(0,\infty)$ satisfying $0<a_\lambda<x_\lambda<b_\lambda$.			
		We show that these are the only fixed points of $g$ in $[0,\infty)$. Since $g(0)>0$ as mentioned earlier, $0$ is not a fixed point of $g$. Thus, we consider fixed points of $g$ in $(0,\infty)$. By Proposition \ref{negative_schwarzian}, we have $Sf_\lambda(x)<0$ and  by Corollary \ref{Double Schwarzian negative}, $Sg(x)<0$ for all $x>0$. Take
		$\Phi(x)=\bigl(g'(x)\bigr)^{-\frac{1}{2}}$.
		Since $g'(x)>0$ for all $x\geq 0$, the function $\Phi$ is well-defined. Differentiating $\Phi$ once, we obtain
		\begin{equation*}
			\Phi'(x)=-\frac{1}{2}\bigl(g'(x)\bigr)^{-\frac{3}{2}}g''(x).
		\end{equation*}
		One more differentiation of $\Phi'$ gives that
		\begin{align*}
			\Phi''(x)
			&=-\frac{1}{2}\left[
			-\frac{3}{2}\bigl(g'(x)\bigr)^{-\frac{5}{2}}
			\bigl(g''(x)\bigr)^2
			+\bigl(g'(x)\bigr)^{-\frac{3}{2}}g'''(x)
			\right]\\
			&=\frac{3}{4}\frac{\bigl(g''(x)\bigr)^2}
			{\bigl(g'(x)\bigr)^{\frac{5}{2}}}
			-\frac{1}{2}\frac{g'''(x)}
			{\bigl(g'(x)\bigr)^{\frac{3}{2}}}\\
			&=-\frac{1}{2\sqrt{g'(x)}}
			\left[
			\frac{g'''(x)}{g'(x)}
			-\frac{3}{2}
			\left(\frac{g''(x)}{g'(x)}\right)^2
			\right].
		\end{align*}
		By the definition of the Schwarzian derivative,
		$Sg(x)=\frac{g'''(x)}{g'(x)}
		-\frac{3}{2}\left(\frac{g''(x)}{g'(x)}\right)^2$.
		Therefore,
		$\Phi''(x)=-\frac{Sg(x)}
		{2\sqrt{g'(x)}}$.
		Since $Sg(x)<0$ and $g'(x)>0$ for all $x\geq 0$, we conclude that
		$\Phi''(x)>0$ for all $x\geq0$. Thus, $\Phi'$ is strictly increasing on $[0,\infty)$. 
		
		\par Since $2$-periodic orbit of $f_\lambda$ gives rise two distinct fixed points of $g$, suppose, to the contrary, that $g$ has four distinct fixed points
		$x_1<x_2<x_3<x_4$. Since $g(x_j)=x_j$ for $j=1,2,3,4$, Rolle's theorem applied to $g$ on each of the intervals $[x_1,x_2]$, $[x_2,x_3]$, and $[x_3,x_4]$ yields points
		$c_1\in(x_1,x_2)$, $c_2\in(x_2,x_3)$, and $c_3\in(x_3,x_4)$ such that
		$$g'(c_1)=g'(c_2)=g'(c_3)=1.$$
		By the definition of $\Phi$, it follows that
		$\Phi(c_1)=\Phi(c_2)=\Phi(c_3)=1$.
		However, this is not possible since $\Phi'$ is strictly increasing. Hence, $g$ has exactly three distinct fixed points on $[0,\infty)$, namely $a_\lambda$, $x_\lambda$, and $b_\lambda$.
		
		From Lemma \ref{Real poles}(3), recall that $0$ is not a pole of $f_\lambda$. Since $F(0)>0$ and $a_\lambda$ is the first positive zero of $F$, we have $F(x)>0$ for $0\leq x<a_\lambda$. Therefore, $g(x)>x$ for $0\leq x<a_\lambda$. Moreover, since $g$ is strictly increasing and $x<a_\lambda$, we have $g(x)<g(a_\lambda)=a_\lambda$. Define $u_0=0$ and $u_{n+1}=g(u_n)$. 
		Thus, $\{u_n\}_{n\geq 1}$ is increasing and bounded above by $a_\lambda$, and hence converges to a fixed point of $g$. In other words,
		$\lim_{n\to\infty}f_\lambda^{2n}(0)=a_\lambda$.
		Again by continuity of $f_\lambda$,
		$\lim_{n\to\infty}f_\lambda^{2n+1}(0)=f_\lambda(a_\lambda)=b_\lambda$. Therefore, the orbit of $0$ converges to the $2$-cycle $\{a_\lambda,b_\lambda\}$. Similarly, for any  $0<x<a_\lambda$, $\lim_{n\to\infty}f_\lambda^{2n}(x)=a_\lambda$. Thus, $\lim_{n\to\infty}f_\lambda^{2n+1}(x)=f_\lambda(a_\lambda)=b_\lambda$. 
		\begin{figure}[ht]
			\centering
			\includegraphics[width=\textwidth]{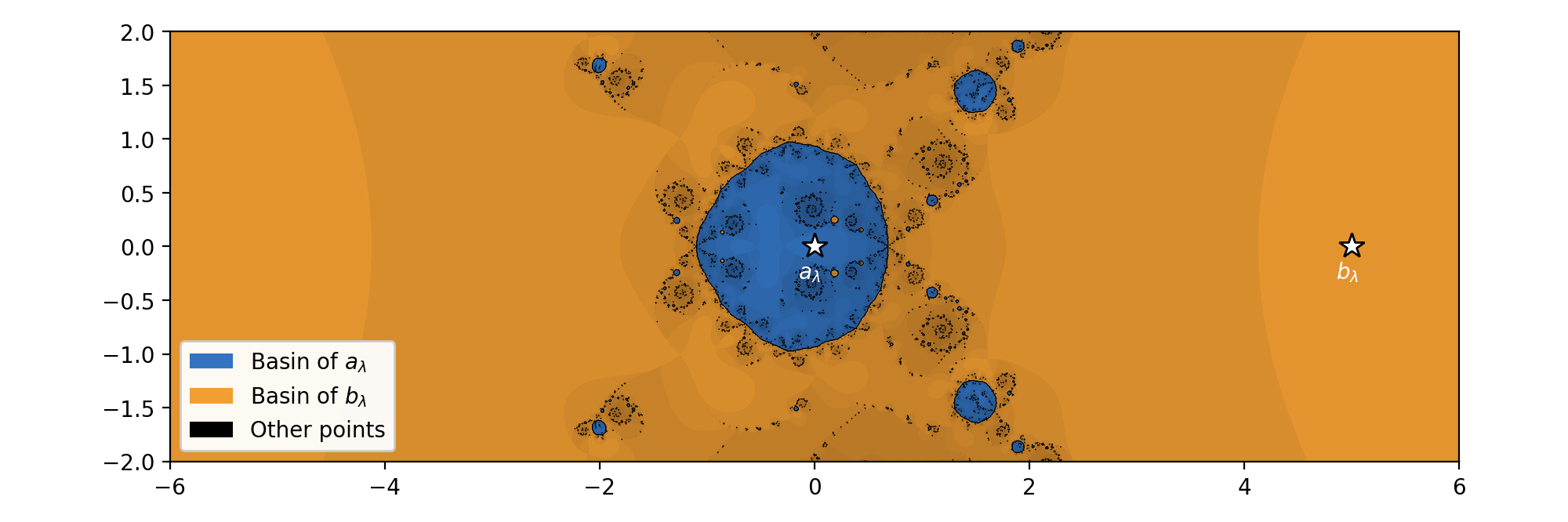}
			\centering
			\includegraphics[width=0.8\textwidth]{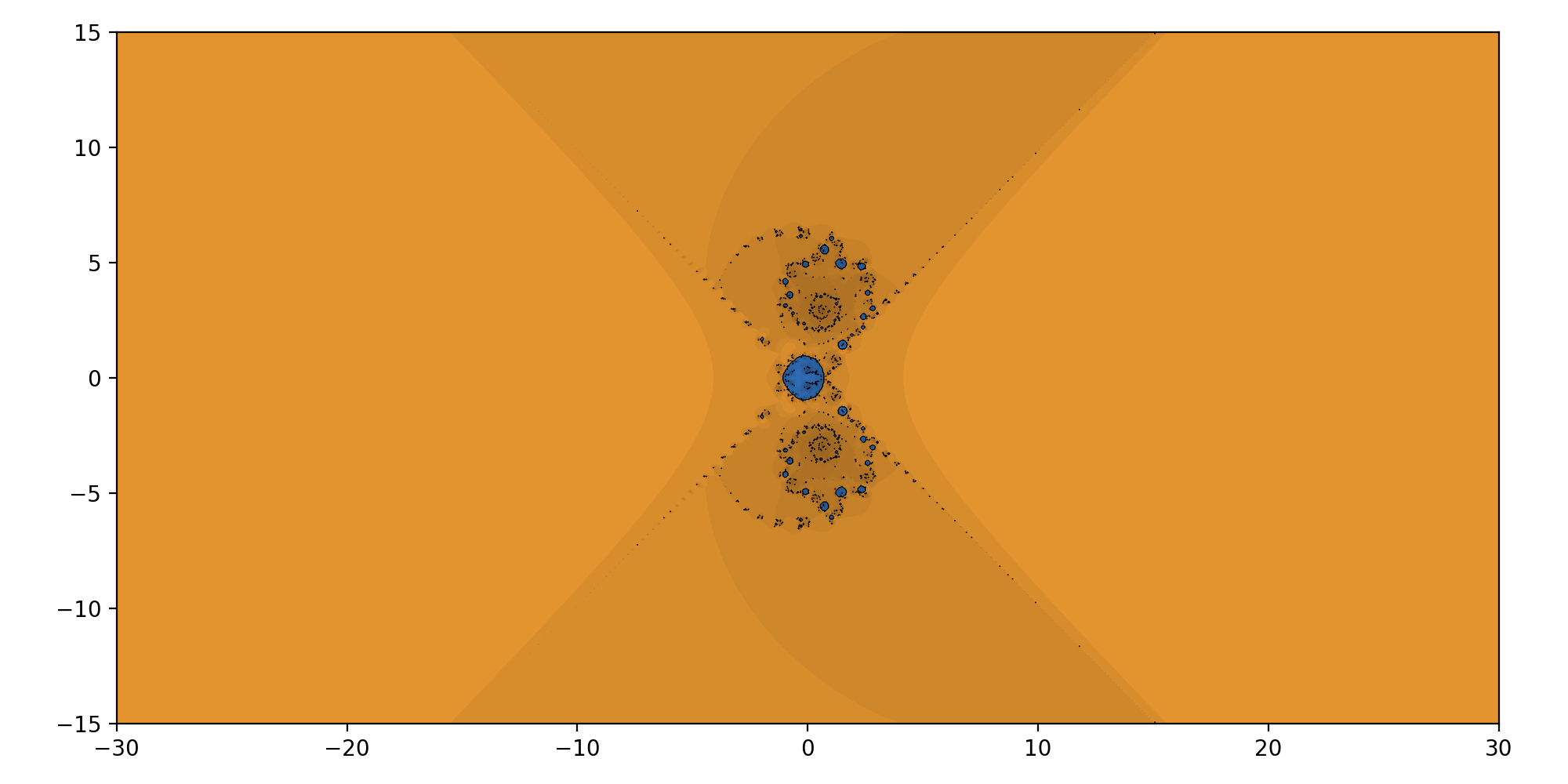}
			\caption{For $\lambda=-0.8$, the blue and orange regions respectively represent the basin of $a_\lambda\approx1.3888\times 10^{-11}$ and $b_\lambda\approx4.9999\}$ under $f_\lambda^2$ and $a_\lambda$, $b_\lambda$ are marked by white `Star'. The lower panel corresponds to a larger viewing window of the same picture.}
			\label{2 periodic cycle}
		\end{figure}
		
		\par Finally, since $F(x)>0$ for $x<a_\lambda$ and $a_\lambda$ is the first positive zero of $F$, we have $F'(a_\lambda)\leq 0$. Hence $g'(a_\lambda)\leq 1$. On the other hand, $g'(a_\lambda)>0$, since $g$ is strictly increasing. Consequently, $0<g'(a_\lambda)\leq1$. But $g'(a_\lambda)=f_\lambda'(a_\lambda)f_\lambda'(b_\lambda)$ is precisely the multiplier of the $2$-cycle. Thus, the $2$-cycle is attracting if $g'(a_\lambda)<1$ and parabolic if $g'(a_\lambda)=1$.

		\par Since all the real poles of $f_\lambda$ are negative by Lemma \ref{Real poles}(3), we consider $q_\lambda<0$ is a real pole of $f_\lambda$. Note that $f_\lambda(a_\lambda)=b_\lambda$ and let $U_{a_\lambda}$ be the Fatou component containing $a_\lambda$. By earlier discussion, we have already shown that $[0,a_\lambda)\subset U_{a_\lambda}$. Since the bov $0$ lies in $U_{a_\lambda}$, by Lemma \ref{Infinitely connected}, $U_{a_\lambda}$ is infinitely connected. Moreover, by the same lemma, $U_{b_\lambda}$ is also infinitely connected. Since $[q_\lambda, a_\lambda)$ is mapped onto $(b_\lambda,\infty)$ and $(b_\lambda,\infty)$ is mapped onto $(0, a_\lambda)$. This shows that $U_{b_\lambda}$ is unbounded. Hence by Lemma \ref{Infinitely connected}, we have $U_{b_\lambda}$ is infinitely connected. Since $U_{b_\lambda}$ is a preimage component of $U_{a_\lambda}$, all the complementary components of $U_{b_\lambda}$ are bounded by the definition of bov. So, $U_{a_\lambda}$ must be bounded (a figure for the basin of $a_\lambda$ and $b_\lambda$ is given in Figure \ref{2 periodic cycle}). This implies that the Julia set of $f_\lambda$ is disconnected but not totally disconnected.  
		
		\par Since $f_\lambda$ has a $2$-periodic attracting (or parabolic) domain containing the bov, the last part of the proof directly follows from Lemma \ref{2-periodic Fatou component}. This completes the proof.
	\end{proof}

\begin{figure}[ht]
		\centering
		\includegraphics[width=\textwidth]{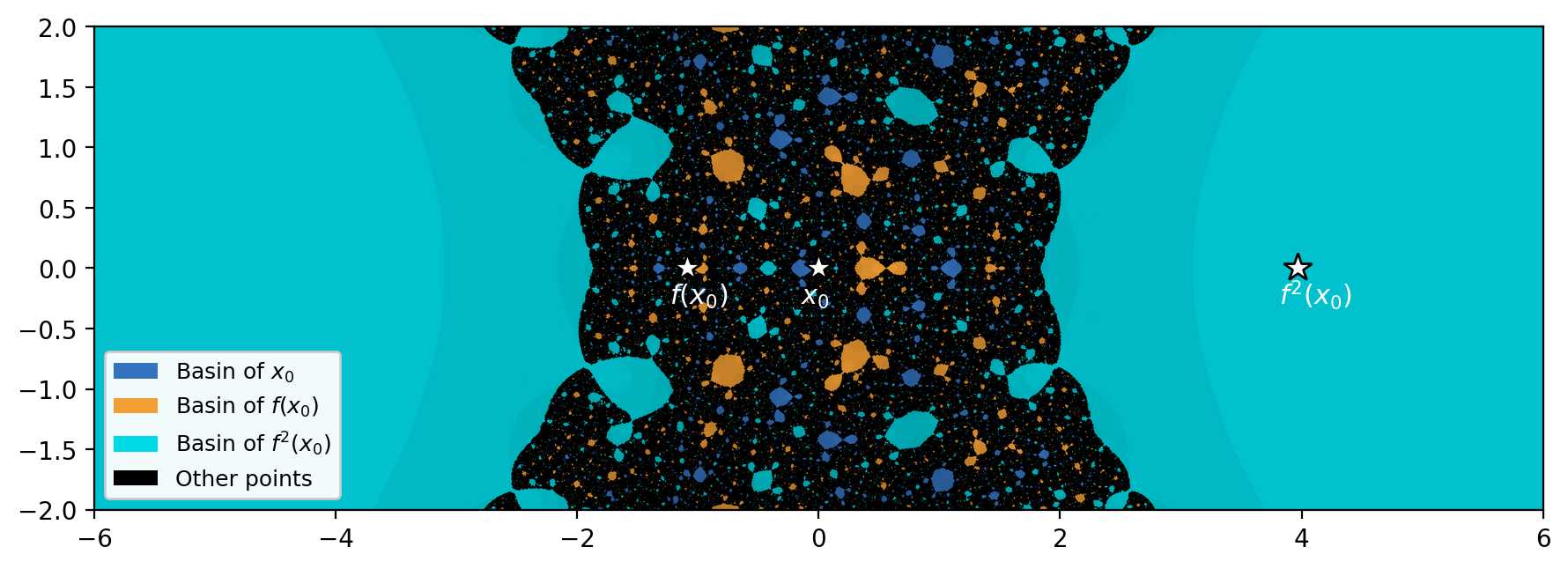}
		\centering
		\includegraphics[width=0.8\textwidth]{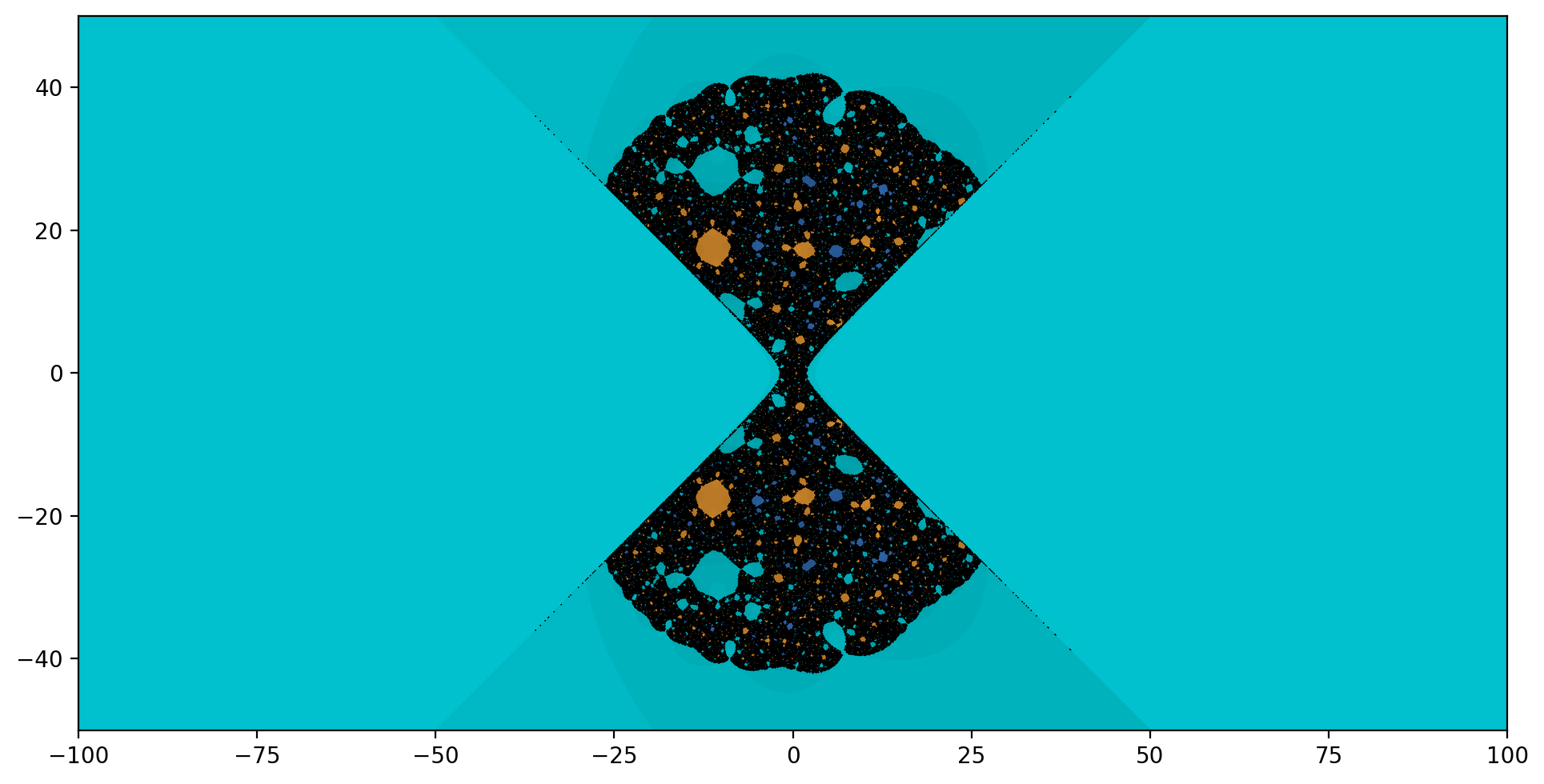}
		\caption{The basins of attraction of three periodic points $x_0$, $f(x_0)$ and $f^2(x_0)$ are given in blue, orange and cyan colors respectively. Other points which do not lie in these basins are marked in black. The lower panel corresponds to a larger viewing window of the same picture.}
		\label{3 periodic cycle}
	\end{figure}

	Now we present the proof of Theorem \ref{Thm 3 periodic}, which uses several numerical estimates and Lemma \ref{BOV}, \ref{Infinitely connected}.
	\begin{proof}[\bf{Proof of Theorem \ref{Thm 3 periodic}}]
		Let $g=f_{-1.92}\circ f_{-1.92}\circ f_{-1.92}$ and $F(x)=g(x)-x$. Take $a=1.5\times 10^{-7}$ and let $I=[0,a]$.	First we show that $F$ is strictly decreasing in $I$ and $F(0)>0$, $F(a)<0$. In order to do so, put $\varphi(t)=e^{t^{2}}+t-1.92$, so that $f=\frac{1}{\varphi}$ and
		$$
		f'(t)=-\frac{\varphi'(t)}{\varphi(t)^{2}}=-\frac{1+2te^{t^{2}}}{\varphi(t)^{2}} .
		$$
		For $x\in I$ write
		$$
		u=f(x),\qquad v=f(u)=f^{2}(x),\qquad g(x)=f(v)=\frac{1}{\varphi(v)}.
		$$
		
		\par 	First, we find a suitable bound of $f$ in $I$. For $x\in I$, we have $0\leq e^{x^{2}}-1\leq 2x^{2}\leq 2a^{2}$. Since $\varphi$ is strictly increasing on $I$, we have
		$$
		-0.92=\varphi(0)\leq \varphi(x)\leq -0.92+a+2a^{2}<-0.9199.
		$$
		Thus $\varphi(x)<0$, and $\varphi(x)^{2}>{(0.9199)}^{2}$ for all $x\in I$. It is easy to observe that $f$ is decreasing on $I$ and hence $f(a)\leq u\leq f(0)$.  Also, for any $x\in I$
		$$
		|f'(x)|\leq \frac{1+2ae^{a^{2}}}{{(0.9199)}^{2}}<1.2.
		$$ Now
		$f(0)=-\frac{1}{0.92}=-\frac{25}{23}\approx -1.0869565<-1.08695$, and
		$f(a)=-\frac{1}{\varphi(a)}\geq -\frac{1}{(-0.92+a+2a^{2})}>-1.08696$, because
		$\frac{1}{(0.92-a-2a^{2})}\approx 1.0869567<1.08696$. We summarize as: for every $x\in I$ \begin{equation}\label{First derivative}
			\varphi(x)<-0.9199,~
			f'(x)<0,~ |f'(x)|<1.2, ~ \mbox{and}~ -1.08696<u=f(x)<-1.08695.
		\end{equation}
		
		\par We now find an estimate of the derivative of $f$ at any point $u\in(-1.08696, -1.08695)$. Clearly, if $u\in(-1.08696, -1.08695)$, $|u|>1$ and $e^{u^{2}}>e$, so $\varphi'(u)=1+2ue^{u^{2}}<1-2e<0$.
		Hence $\varphi$ is decreasing there and
		$$
		\varphi(-1.08695)<\varphi(u)<\varphi(-1.08696).
		$$ Numerically,
		$\varphi(-1.08695)\approx 0.25218>0.2521$ and   $\varphi(-1.08696)\approx 0.25224<0.25226$.
		Therefore, $v=\frac{1}{\varphi(u)}\in(\frac{1}{0.25226}, \frac{1}{0.2521})\subset(3.9641,3.9667)$.
		
		Next, $f'(u)=-\frac{\varphi'(u)}{\varphi(u)^{2}}>0$ because $\varphi'(u)<0$. Moreover
		$u^{2}<1.1816$, so $e^{u^{2}}<e^{1.1816}<3.26$, and we have 
		\begin{equation}\label{Second derivative}
			f'(u)=\frac{2|u|e^{u^{2}}-1}{\varphi(u)^{2}}
			<\frac{2(1.08696)(3.26)-1}{{(0.2521)}^{2}}<\frac{6.09}{0.0635}<100 .
		\end{equation}
		\par Similarly, we now find a suitable bound of the derivative of $f$ in $(3.9641, 3.9667)$. Let $3.9641<v<3.9667$ then we have $\varphi(v)=e^{v^{2}}+(v-1.92)>e^{v^{2}}>0$. Also
		$1+2ve^{v^{2}}>0$, so $f'(v)<0$. Since $v^{2}>15$ and
		$e^{15}=(e^{3})^{5}>20^{5}=3.2\times10^{6}$,
		\begin{equation}\label{Third derivative}
			|f'(v)|=\frac{1+2ve^{v^{2}}}{\varphi(v)^{2}}
			<\frac{1+2ve^{v^{2}}}{e^{2v^{2}}}
			=e^{-2v^{2}}+2ve^{-v^{2}}
			<\frac{1}{(3.2\times10^{6})^{2}}+\frac{2(3.9667)}{3.2\times10^{6}}
			<3\times10^{-6}.
		\end{equation}
		\par For every $x\in I$, by the chain rule of differentiation
		$$
		g'(x)=f'(v)f'(u)f'(x).
		$$
		In particular, we have
		\begin{equation}\label{g is decreasing}
			0<g'(x)<(3\times10^{-6})\times 100\times 1.2=3.6\times10^{-4}<1.
		\end{equation}
		Hence, $F'(x)=g'(x)-1<0$ on $I$, i.e., $F$ is strictly decreasing on $[0,a]$.
		
		\par By Inequality (\ref{Third derivative}), $\varphi(v)>0$, so
		$g(0)=\frac{1}{\varphi(v)}>0$. Since $F(0)=g(0)-0$, we get $F(0)>0$.
		
		\par Similarly, By Inequalities (\ref{Second derivative}) and (\ref{Third derivative}), $v=f^{2}(a)>3.9641$.
		Since
		$\varphi'(t)=1+2te^{t^{2}}>0$, $\varphi$ is increasing on $(0,\infty)$ and hence
		$$
		\varphi(v)>\varphi(3.9641)=e^{{(3.9641)}^{2}}+3.9641-1.92>6.676\times10^{6}
		>\frac{1}{a}=6.6667\times10^{6}.
		$$ Consequently,
		$$
		g(a)=\frac{1}{\varphi(v)}<1.498\times10^{-7}<1.5\times10^{-7}=a,
		$$
		so $F(a)<0$. (Numerically, $g(a)\approx1.48976072\times10^{-7}$ and
		$F(a)\approx-1.0239\times10^{-9}$.)
		\par Since $F$ is continuous on $[0,a]$ with $F(0)>0>F(a)$, by the intermediate value
		theorem it has a zero $x_0\in(0,a)$; it is unique because $F$ is strictly
		decreasing. Then $g(x_0)=x_0$. Moreover $f(x_0)<0<x_0$ by Inequality (\ref{First derivative}),
		so $x_0$ is not a fixed point of $f$ and thus, its orbit
		$\{x_0,f(x_0),f^{2}(x_0)\}$
		has exact period $3$. Numerically, \begin{equation*}
			x_0\approx1.48975935\times10^{-7},~ f(x_0)\approx-1.08695670~\mbox{and}~ f^{2}(x_0)\approx3.96478004.
		\end{equation*} 
		
		\par The remaining part is to show that the periodic cycle $\{x_0,f(x_0),f^{2}(x_0)\}$ is attracting and there is an infinite connected $3$-periodic attracting domain of $f$.
		
		\par Since $x_0\in I$, from Inequality (\ref{g is decreasing}) it follows that $g'(x_0)<1$. Therefore, $x_0$ is a $3$-periodic attracting point of $f$ and consequently there is a corresponding $3$-periodic attracting cycle $\{U,f(U),f^{2}(U)\}$ say. Thus, it is enough to show that at least one of $U,f(U),f^{2}(U)$ is infinitely connected.
		
		\par In order to do so, we show that $0$ lies in the basin of the cycle $\{x_0,f(x_0),f^{2}(x_0)\}$. Since $F(0)>0$ and $x_0$ is the first positive zero of $F$. Thus, we have $F(x)>0$ for $0\leq x<x_0$. Therefore, $g(x)>x$ for $0\leq x<x_0$. Moreover, since $g$ is strictly increasing and $x<x_0$, we have $g(x)<g(x_0)=x_0$. Define $u_0=0$ and $u_{n+1}=g(u_n)$.
		Thus, $\{u_n\}_{n\geq 1}$ is increasing and bounded above by $x_0$, and hence converges. By continuity of $g$, the limit point is a fixed point of $g$. Since $x_0$ is the only fixed point of $g$ in $[0,x_0]$, it follows that this $x_0$ is the only limit point. Hence, $\lim_{n\to\infty}f^{3n}(0)=x_0$.
		
		\par By the discussion in the above paragraph, $[0,x_0)\subset U$. Recall that $f$ has bov at $0$ by Lemma \ref{BOV} and the bov lies in the Fatou component $U$. Hence, by Lemma \ref{Infinitely connected}, $U$ is infinitely connected. Moreover, by the same lemma, $f(U)$ and $f^2(U)$ are infinitely connected. This completes the proof.
	\end{proof}	
	Figure~\ref{3 periodic cycle} illustrates the three basins of attraction for the cycle $\{x_0,f(x_0),f^{2}(x_0)\}$.
	
	\begin{Remark}
		By the final paragraph of the proof of Theorem~\ref{zero_attracting_2cycle}, the attracting domain $f(U)$ associated with the $3$-periodic point $f(x_0)$ of $f$ is unbounded. Consequently, both $U$ and $f^2(U)$ lie in bounded complementary components of $f(U)$ and are therefore bounded.
	\end{Remark}
	
	\par Theorem~\ref{Thm 3 periodic} naturally motivates the following question.
	\begin{question}
		For every integer $n \geq 4$, does there exist a parameter $\lambda \in \mathbb{R}$ for which $f_\lambda$ admits an infinitely connected  $n$-periodic Fatou component?
	\end{question}

	\section{Funding}
	The first author is supported by the University Grants Commission, Govt. of India through a Senior Research Fellowship.


\begin{thebibliography}{100}
		%\bibitem{Baker 1975}
		%Baker, I. N., The domains of normality of an entire function, Ann. Acad. Sci. Fenn. Ser. A I Math. 1 (1975), no. 2, 277–283.
		\bibitem{Baker 1976}
		Baker, I. N.,  An entire function which has wandering domains, J. Austral. Math. Soc. Ser. A 22 (1976), no. 2, 173–176.
		\bibitem{Baker 1984}
		Baker, I. N., Wandering domains in the iteration of entire functions, Proc. London Math. Soc. 49 (1984), no. 3, 563–576.
		%		\bibitem{Baker 1985}
		%		Baker, I. N., Some entire functions with multiply-connected wandering domains, Ergodic Theory Dynam. Systems 5 (1985), no. 2, 163–169.
		%	\bibitem{Baker 1988}
		%	Baker, I. N., \emph{Infinite limits in the iteration of entire functions}, Ergodic Theory Dynam. Systems  8 (1988), no.~4, 503--507.
		%	\bibitem{Baker Dominguez 2000}
		%	Baker, I. N.; Domínguez, P., \emph{Some connectedness properties of Julia sets}, 
		%	Complex Variables Theory Appl. 41 (2000), no. 4, 371–389.
		%	\bibitem{Beardon Pom 1978}
		%	Beardon, A. F.; Pommerenke, Ch., \emph{The Poincaré metric of plane domains}, J. London Math. Soc. (2) 18 (1978), no. 3, 475–483.
		
		%		\bibitem{BakerKotusLu 1990}
		%		Baker, I.~N.;  Kotus, J.; L\"u Y.~N., Iterates of meromorphic functions. II. Examples of wandering domains, J. London Math. Soc. (2) 42 (1990), no.~2, 267--278.
		%		\bibitem{BakerKotusLu 1991}
		%		Baker, I.~N.;  Kotus, J.; L\"u Y.~N., Iterates of meromorphic functions. III. Preperiodic domains, Ergodic Theory Dynam. Systems 11 (1991), no.~4, 603–618.
		
		\bibitem{Berg 1993} Bergweiler, W., Iteration of meromorphic functions, Bull. Amer. Math. Soc. (N.S.) 29 (1993), no. 2, 151–188.
		%\bibitem{BergEreme 1995}
		%Bergweiler, W.; Eremenko, A., On the singularities of the inverse to a meromorphic function of finite order, Rev. Mat. Iberoamericana 11 (1995), no. 2, 355–373.
		%	\bibitem{BergZheng 2011} 
		%	Bergweiler, W.; Zheng, J. H., \emph{On the uniform perfectness of the boundary of multiply connected
			%		wandering domains},  J. Aust. Math. Soc. 91 (2011) 289–311.
		%	\bibitem{BergRippStall 2013}
		%	Bergweiler, W.; Rippon, J. R.; Stallard, M. G., \emph{Multiply connected wandering domains of entire functions}, Proc. London Math. Soc. 107 (2013), no. 3, 1261–1301.
		%		\bibitem{Bolsch 1999}
		%		Bolsch, A., Periodic Fatou components of meromorphic functions, Bull. London Math. Soc. 31 (1999), no. 5, 543–555.
		%	\bibitem{CaoWang 2002}
		%	C. L. Cao, Y. F. Wang, \emph{On the simple connectivity of Fatou components}, Acta Math. Sin. (Engl. Ser.) 18 (2002), no.4, 625–630.
		%	\bibitem{CaoWang 2024}
		%	Cao, C.; Wang, Y., On the dynamics of entire maps with symmetry, J. Dynam. Differential Equations 36 (2024), no. 1, 279–319.
		\bibitem{ChakraChakrabortyNayak 2016}
		Chakra, T. K.; Chakraborty, G.; Nayak, T., Baker omitted value, Complex Var. Elliptic Equ. 61 (2016), no. 10, 1353–1361.
		\bibitem{Corless 1996}
		Corless, R.~M.  et al., On the Lambert $W$ function, Adv. Comput. Math. 5 (1996), no.~4, 329--359.
		
		\bibitem{DasNayak 2024}
		Das, S.; Nayak, T., Sum of the exponential and a polynomial:
		singular values and Baker wandering
		domains, Complex Var. Elliptic Equ. 70 (2025), no 10, 1831–1847.
		
		%		\bibitem{DasNayak 2026}
		%		Das, S.; Nayak, T., A Survey of Baker Wandering Domains,
		%		arXiv:2604.08264  (2026).
		
		\bibitem{DasGhoraNayak 2026}
		Das, S.; Ghora, G.; Nayak, T., Exponential polynomials with Baker omitted value,
		arXiv:2604.24154  (2026).
		
		%	\bibitem{Devaney2010}
		%	Devaney, R. L., 
		%	Complex exponential dynamics,
		%	in \emph{Handbook of Dynamical Systems}, Vol.~1B,
		%	H. W. Broer and B. Hasselblatt, eds.,
		%	North-Holland, Amsterdam, 2010, pp.~125--223.
		%	
		%	\bibitem{Fagella 1995}
		%	Fagella, N., \emph{Limiting dynamics for the complex standard family}, Internat. J. Bifur. Chaos Appl. Sci. Engrg. 5 (1995), no.~3, 673--699.
		\bibitem{GhoraNayakSahoo 2021}
		Ghora, S.; Nayak, T.; Sahoo, S., On Fatou sets containing Baker omitted value, J. Dynam. Differential Equations   35 (2023), no. 3, 2621–2639.
		
		\bibitem{GuruNayakSahoo 2007}
		Guru~Prem~Prasad, M.; Nayak, T., Dynamics of $\{\lambda\tanh(e^z): \lambda\in\mathbb{R}\setminus\{0\}\}$, Discrete Contin. Dyn. Syst. 19 (2007), no.~1, 121--138.
		
		\bibitem{GuruNayakSahoo 2010}
		Guru~Prem~Prasad, M.; Nayak, T., Iteration of certain meromorphic functions with unbounded singular values, Ergodic Theory Dynam. Systems  30 (2010), no.~3, 877--891.
		\bibitem{Iversen 1914}
		Iversen, F., Recherches sur les fonctions inverses des fonctions meromorphes, These de Helsingfors, (1914).
		
		\bibitem{KeenKotus 1997}
		Keen, L.; Kotus, J.,  Dynamics of the family $\lambda\tan z$, Conform. Geom. Dyn. 1 (1997), 28--57.
		%	\bibitem{Hinkkanen 1993}
		%	Hinkkanen, A.; Sahoo, S., \emph{Julia sets of rational functions are uniformly perfect}, 	Math. Proc. Cambridge Philos. Soc. 113 (1993), no. 3, 543–559.
		%	
		
		\bibitem{Lehto 1987}
		Lehto, O.~E.,  Univalent functions and Teichm\"uller spaces, Graduate Texts in Mathematics, 109, Springer, New York, (1987).
		
		
		%	
		%	\bibitem{Jang 1992}
		%	Jang, C.~M.,  \emph{Julia set of the function $z\exp(z+\mu)$}, Tohoku Math. J. (2) 44 (1992), no.~2, 271--277.	
		%	%\bibitem{Rempe Sixsmith}
		%	%Gillen, L. R.; Sixsmith, D., Hyperbolic entire functions in the Eremenko-Lyubich class: Class $\mathcal{B}$ or not class $\mathcal{B}$?, Math. Z. (2017), no. 286, 783-800.
		%	\bibitem{Kisaka 1998}
		%	Kisaka, M., \emph{On the connectivity of Julia sets of transcendental entire functions}, Ergodic Theory Dynam. Systems 18 (1998), no. 1, 189–205.
		%	
		%	\bibitem{Kremer 2001}
		%	Kremer, D., \emph{Some investigations on the dynamics of the family $\lambda z\exp(z)$}, Complex Variables Theory Appl.  45 (2001), no.~4, 355--370.	
		%	\bibitem{KurodaJang 1997}
		%	Kuroda, T.;  Jang, C.~M., \emph{Julia set of the function $z\exp(z+\mu)$. II}, Tohoku Math. J. (2)  49 (1997), no.~4, 577--584.
		%	\bibitem{Mane 1992}
		%	Mañé, R.; Rocha, L.F.D., \emph{Julia sets are uniformly perfect}, Proc. Amer. Math. Soc. 116 (1992), no. 1, 251–257.
		%	
		%	\bibitem{Markushevich}
		%	Markushevich, A.I., \emph{Theory of Functions of a Complex Variable}, vol. II, rev. ed., trans. R.A. Silverman, Prentice-Hall, Englewood Cliffs, N.J., (1965), pp. 363–368.
		%	\bibitem{Morosawa}
		%	Morosawa, S., \emph{Dynamical convergence of a certain family to $f_a(z)=z+e^z+a$}, Ann. Acad. Sci. Fenn. Math.   40 (2015), no. 1, 449–463.
		%	
		\bibitem{Nayak 2015}
		Nayak, T., On Fatou components and omitted values, Contemp. Math., 639, American Mathematical Society, Providence, RI, 2015, 349–358.
		%	\bibitem{Petek 1998}
		%	Petek, P.;  Rugelj, S. M., \emph{Dynamics of $\lambda+z+e^z$}, J. Math. Anal. App. 222 (1998), 38-63.
		%	%\bibitem{Rempe 2019}
		%	%Rempe-Gillen, L.; Sixsmith, D., On connected preimages of simply-connected domains under entire functions, Geom. Funct. Anal.29(2019), no.5, 1579–1615.
		%		\bibitem{RipponStallard 2008}
		%		Rippon, P. J.; Stallard, G. M., On multiply connected wandering domains of meromorphic functions, J. Lond. Math. Soc. (2) 77 (2008), no. 2, 405–423.
		%	%\bibitem{David J Sixsmith 2018}
		%	%Sixsmith, J. D., Dynamics in the Eremenko-Lyubich class, Conformal Geometry and Dynamics (2018), no. 22, 185-224.
		%	\bibitem{complex-polynomials} Sheil-Small, T., \emph{Complex Polynomials}, Cambridge University Press (2009).
		%	\bibitem{Norbert S} Steinmetz, N., \emph{Nevanlinna theory, normal families, and algebraic differential equations}, Springer, Cham, (2017), xviii+235 pp.
		%	%\bibitem{WangYang 2003}
		%	%X. Wang, C. C. Yang, \emph{On the Fatou components of two permutable transcendental entire functions}, J. Math. Anal. Appl.278(2003), no.2, 512–526.
		%	\bibitem{asymptoticvalue-book}
		%	Zhang, G. H., \emph{Theory of entire and meromorphic functions. Deficient and asymptotic values and singular directions}, Translated from the Chinese by Yang, C.-C., Translations of Mathematical Monographs, 122, American Mathematical Society, Providence, RI, 1993.
		%	\bibitem{Zheng 2002}
		%	Zheng, J. H., \emph{On uniformly perfect boundary of stable domains in iteration of meromorphic functions II},
		%	Math. Proc. Cambridge Philos. Soc.132(2002), no.3, 531–544.
	\end{thebibliography}
\end{document}